\documentclass[11pt,a4paper]{article}
\usepackage[margin=28mm]{geometry}
\usepackage{amsmath,amssymb,amsthm}
\usepackage{tikz-cd}
\usepackage{xcolor}
\newtheorem{theorem}{Theorem}[section]
\newtheorem{proposition}[theorem]{Proposition}
\newtheorem{corollary}[theorem]{Corollary}
\theoremstyle{definition}
\newtheorem{definition}[theorem]{Definition}
\newtheorem{example}[theorem]{Example}
\newtheorem{problem}[theorem]{Problem}
\newtheorem{remark}[theorem]{Remark}
\newcommand{\End}{\operatorname{End}}
\newcommand{\Hom}{\operatorname{Hom}}
\title{Image Multiplication Modules over Commutative Rings}
\author{Violeta Leoreanu-Fotea and Erisa Cump\u{a}ratu\\[2mm]
\small Faculty of Mathematics\\
\small Alexandru Ioan Cuza University of Ia\c{s}i\\
\small Bd. Carol I, No. 11, 700506 Ia\c{s}i, Romania\\[1mm]
\small foteavioleta@gmail.com\\
\small erisaandreea@gmail.com}

\date{}
\begin{document}
\maketitle
\begin{abstract}
We study image multiplication modules (IMM-modules),
in which every endomorphism image is an ideal multiple
of the module. We characterize arbitrary direct sums
of IMM-modules and establish local-global criteria.
Over integrally closed domains, nonzero finitely
generated torsion-free IMM-modules are precisely the
modules of rank one. We characterize Pr\"ufer domains
and Artinian principal ideal rings in terms of
IMM-modules. Particular attention is given to Artinian
local rings with square-zero maximal ideal. We establish
dimension bounds and a linear algebra criterion for
the IMM-property. When the maximal ideal has dimension
two over the residue field, the faithful finitely
generated IMM-modules are, up to isomorphism, the
regular module and the injective hull of the residue
field. In dimension three, we determine the possible
top and radical dimensions in the split case and
construct an IMM-module with nonscalar endomorphisms.
We also describe the Jacobson radical of the
endomorphism ring and characterize finitely generated
modules whose quotients are IMM.
\end{abstract}


\section*{Introduction}
Multiplication modules provide a natural connection between the ideal structure of a commutative ring and the submodule structure of a module. An $R$-module $M$ is a multiplication module if every submodule $N$ of $M$ can be written as $N=IM$ for some ideal $I$ of $R$. This class was studied by Barnard \cite{barnard} and El-Bast and Smith \cite{elbast}, among others \cite{smith,naoum}. Endomorphisms of multiplication and comultiplication modules have also been studied in \cite{choismith,choi,ansari}. In particular, the relation between scalar multiplication and endomorphisms suggests considering weaker conditions involving only distinguished submodules of $M$.

In this paper, we consider modules for which every endomorphic image is an ideal multiple of the module. We call such modules image multiplication modules (IMM-modules). Every multiplication module is IMM, but the converse does not hold, even for finitely generated modules over Noetherian domains. Unlike the multiplication condition, the IMM-property depends directly on the action of the endomorphism ring. In particular, every endomorphic image of an IMM-module is fully invariant. This viewpoint also connects our study with Rickart and dual Rickart modules, whose defining conditions concern kernels and images of endomorphisms, respectively \cite{rickart,dualrickart}.

We first characterize arbitrary direct sums by an orthogonality condition on ideals, recovering the comaximal annihilator criterion for finite sums of finitely generated modules. We establish a local-to-global criterion for finitely generated modules and a localization theorem for finitely presented modules. Over an integral domain, a finitely generated IMM-module of positive rank necessarily has rank one. Over an integrally closed domain, the converse holds for nonzero finitely generated torsion-free modules. We also show that finitely presented IMM-modules over Pr\"ufer domains are precisely the multiplication modules. We characterize Pr\"ufer domains among integrally closed domains and relate the rank-one IMM-property to extension of principal ideals in the endomorphism ring. Standard facts on localization, integral dependence and valuation domains are used in these arguments \cite{am,gilmer}.

The Artinian case exhibits a different behavior. We construct faithful noncyclic IMM-modules and describe the Jacobson radical of their endomorphism rings. A central result concerns Artinian local rings with square-zero maximal ideal. We establish dimension bounds relating the maximal ideal, the top and the radical of a faithful IMM-module. Together with Matlis duality \cite{matlis}, these bounds yield a complete classification when the maximal ideal has dimension two: the only faithful finitely generated IMM-modules, up to isomorphism, are the regular module and the injective hull of the residue field. This classification does not require a coefficient field. {\color{black}For dimension three, we obtain sharp bounds on the top and radical dimensions in the split case and exhibit nonscalar endomorphisms of faithful IMM-modules.} We also characterize Artinian principal ideal rings by the cyclicity of their finitely generated IMM-modules. Finally, we examine quotients and the connections with Rickart and dual Rickart modules.

The corresponding kernel condition was studied by
Leoreanu-Fotea and Hasi\'c in \cite{KM}, where the
image condition was proposed as a further research
problem \cite[Problem~3]{KM}. Although the two conditions share some
formal properties, their structural behavior is
different. In particular, finite-length KM-modules
are cyclic, whereas IMM-modules need not be cyclic.
This distinction motivates our study of IMM-modules
over Artinian local rings, where Matlis duality
and spaces of linear maps provide the main tools
for the classification results.

A related approach was developed by Leoreanu-Fotea, Tekir and Erdemir in \cite{SKM}, where split kernel multiplication (SKM) modules are defined by requiring every submodule $N$ of $M$ to admit a decomposition $N=IM\oplus\ker f$, for some ideal $I$ of $R$ and $f\in\End_R(M)$. While the SKM-property combines ideal multiples and endomorphism kernels to describe all submodules, the IMM-property concerns only endomorphism images.

Throughout, $R$ denotes a commutative ring with identity and $M$ a unitary $R$-module.

\section{Definitions and examples}
For a submodule $N$ of $M$, write $(N:_R M)=\{r\in R:rM\subseteq N\}$ and $\operatorname{Ann}_R(M)=(0:_R M)$. For an ideal $I$, the product $IM$ consists of finite sums of elements $rx$ with $r\in I$ and $x\in M$. The defining condition below concerns only images of endomorphisms, rather than all submodules. The colon ideal provides a canonical choice of the representing ideal.
We write $\End_R(M)$ for the ring of $R$-linear maps from $M$ to itself, with multiplication given by composition. A scalar endomorphism is a map $x\mapsto rx$ for some $r\in R$. The scalar action defines a ring homomorphism $R\to\End_R(M)$ whose kernel is $\operatorname{Ann}_R(M)$. A module is faithful if this annihilator is zero. It is indecomposable if it is nonzero and cannot be expressed as a direct sum of two nonzero submodules.

The distinction between multiplication modules and IMM-modules is that the former require an ideal representation for every submodule, whereas the latter require it only for submodules that occur as images of endomorphisms. In particular, if every endomorphism is scalar, its image is $(r)M$ and the IMM-condition holds.

\begin{definition}
An $R$-module $M$ is called an \emph{image multiplication module} (briefly, an IMM-module) if, for every $f\in\End_R(M)$, there exists an ideal $I$ of $R$ such that $f(M)=IM$.
\end{definition}
\begin{proposition}
The following conditions are equivalent:
\begin{enumerate}
\item[(i)] $M$ is an IMM-module;
\item[(ii)] $f(M)=(f(M):_R M)M$ for every $f\in\End_R(M)$.
\end{enumerate}
\end{proposition}
\begin{proof}
Suppose that $M$ is an IMM-module. For every $f\in\End_R(M)$, there exists an ideal $I$ of $R$ such that $f(M)=IM$. Hence $I\subseteq(f(M):_R M)$, and consequently $f(M)=IM\subseteq(f(M):_R M)M\subseteq f(M)$. The converse is immediate.
\end{proof}
\begin{proposition}
Every multiplication module is an IMM-module.
\end{proposition}
\begin{proof}
The image of any endomorphism is a submodule of $M$. The conclusion follows from the definition of a multiplication module.
\end{proof}
\begin{example}\leavevmode
\begin{enumerate}
\item[(a)] Every cyclic module is an IMM-module. Indeed, if $M=Rx$ and $N\subseteq M$, then $I=\{r\in R:rx\in N\}$ is an ideal and $N=Ix=IM$.
\item[(b)] $\mathbb Q$ as a $\mathbb Z$-module is an IMM-module but not a multiplication module. Indeed, every nonzero endomorphism of $\mathbb Q$ is surjective, whereas $\mathbb Z$ is a proper nonzero submodule and every nonzero ideal $I$ of $\mathbb Z$ satisfies $I\mathbb Q=\mathbb Q$.
\item[(c)] The $\mathbb Z$-module $\mathbb Z\oplus\mathbb Z$ is not an IMM-module. The projection onto the first component has image $\mathbb Z\oplus 0$, which cannot be expressed as $I(\mathbb Z\oplus\mathbb Z)$ for any ideal $I$ of $\mathbb Z$.
\item[(d)] Let $R=k[X,Y]$, where $k$ is a field, and $M=(X,Y)$. Every endomorphism of $M$ is multiplication by an element of $R$. Indeed, $Yf(X)=Xf(Y)$, and coprimality of $X$ and $Y$ gives $f(X)=aX$ and $f(Y)=aY$ for some $a\in R$. Hence $M$ is an IMM-module. However, $M$ is not a multiplication module, since its localization at $(X,Y)$ is not cyclic.
\end{enumerate}
\end{example}

\section{Basic properties}
An ideal multiple $IM$ is preserved by every endomorphism of $M$. Consequently, the IMM-property imposes restrictions not only on individual images but also on decompositions of the module. Recall that a submodule is fully invariant if it is preserved by every endomorphism.
\begin{proposition}
Every endomorphic image of an IMM-module is fully invariant.
\end{proposition}
\begin{proof}
Let $f,g\in\End_R(M)$. Since $M$ is an IMM-module, there exists an ideal $I$ of $R$ such that $f(M)=IM$. Thus $g(f(M))=Ig(M)\subseteq IM=f(M)$.
\end{proof}
\begin{corollary}
Every direct summand of an IMM-module is fully invariant.
\end{corollary}
\begin{proof}
Every direct summand is the image of its canonical projection. Apply Proposition~2.1.
\end{proof}
\begin{corollary}
If $M$ is an IMM-module, then every idempotent of $\End_R(M)$ is central.
\end{corollary}
\begin{proof}
Let $e^2=e$ in $\End_R(M)$. Both $e(M)$ and $(1-e)(M)=\ker e$ are fully invariant. Every endomorphism $g$ therefore preserves both summands of $M=e(M)\oplus\ker e$. On the first summand $e$ acts as the identity, and on the second it acts as zero. Hence $eg=ge$.
\end{proof}
\begin{proposition}
Every direct summand of an IMM-module is an IMM-module.
\end{proposition}
\begin{proof}
Let $M=A\oplus B$ and $f\in\End_R(A)$. Define $g\in\End_R(M)$ by $g(a+b)=f(a)$. Since $M$ is an IMM-module, there exists an ideal $I$ of $R$ such that $g(M)=IM$. Hence $f(A)=IA\oplus IB$. Since $f(A)\subseteq A$, we obtain $IB=0$ and $f(A)=IA$.
\end{proof}
\begin{proposition}
Let $M$ be an IMM-module and $M=A\oplus B$. Then $\Hom_R(A,B)=0=\Hom_R(B,A)$.
\end{proposition}
\begin{proof}
Let $h\in\Hom_R(A,B)$ and define $g\in\End_R(M)$ by $g(a+b)=h(a)$. Since $A$ is fully invariant, $g(A)\subseteq A$. On the other hand, $g(A)\subseteq B$, so $g(A)\subseteq A\cap B=0$. Hence $h=0$. Interchanging $A$ and $B$ gives the other equality.
\end{proof}

\begin{figure}[htbp]
\centering
\begin{tikzcd}[row sep=large,column sep=small]
& \text{Cyclic modules} \arrow[d] & \\
& \text{Multiplication modules} \arrow[d] & \\
\substack{\text{All endomorphisms}\\\text{are scalar}} \arrow[r] & \boxed{\text{IMM-modules}} \arrow[d] & \substack{\text{Division endomorphism}\\\text{ring}} \arrow[l] \\
& \substack{\text{Modules with fully invariant}\\\text{endomorphic images}} &
\end{tikzcd}
\caption{General implications between module classes.}
\label{fig:general}
\end{figure}
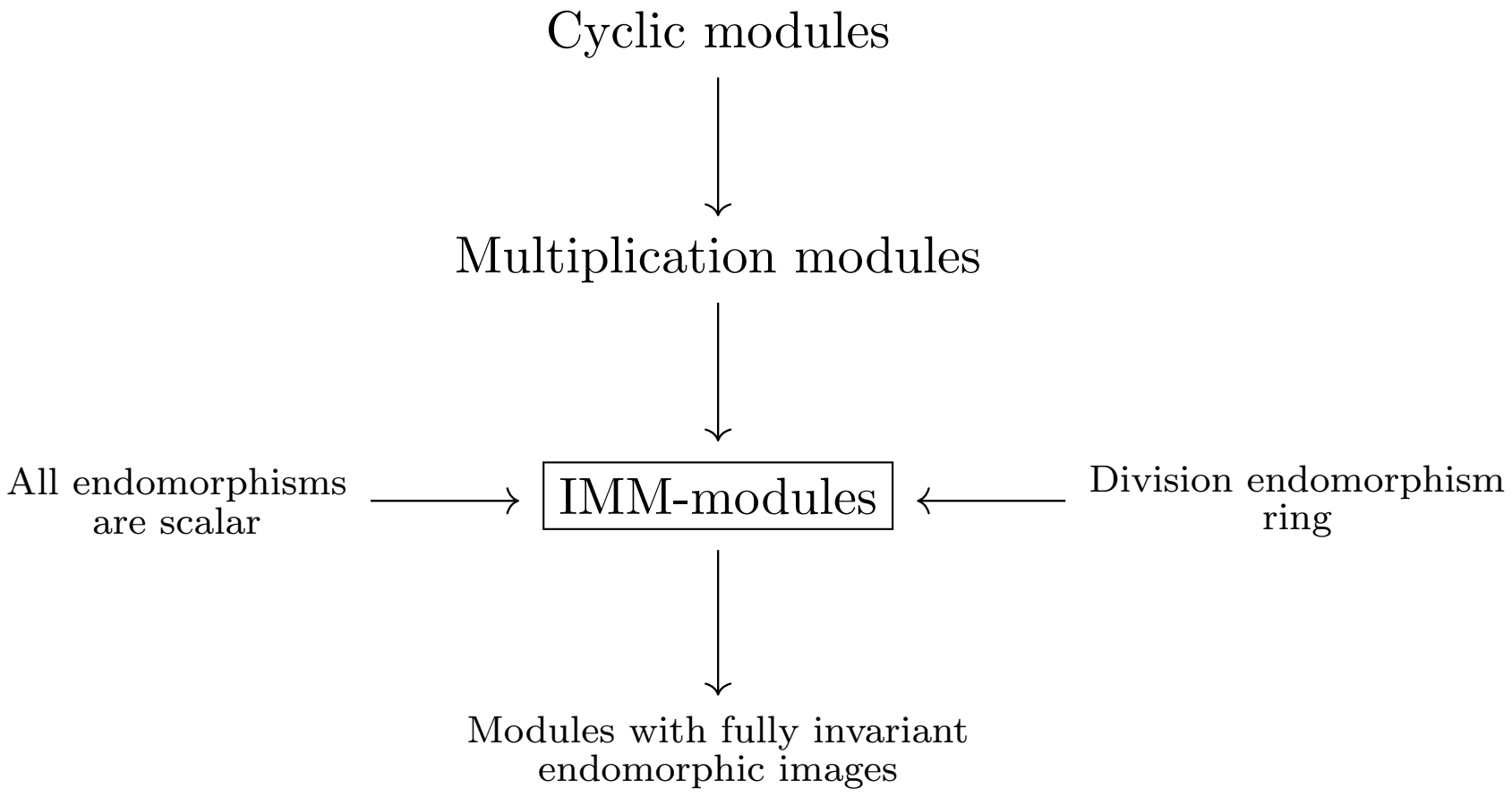
Figure~\ref{fig:general} summarizes the general implications. The converse of the implication from multiplication modules to IMM-modules fails by Example~1.4.

\section{Image multiplication modules over special rings}
Over a local ring, a proper ideal cannot generate a nonzero finitely generated module by Nakayama's lemma. Applying this observation to the image of a projection yields the following restriction.
\begin{theorem}
Every nonzero finitely generated IMM-module over a local ring is indecomposable.
\end{theorem}
\begin{proof}
Suppose that $M=A\oplus B$, where $A,B\neq 0$. Applying the IMM-property to the projection onto $A$, we obtain $A=IM$ for some ideal $I$ of $R$. Thus $A=IA$ and $IB=0$. If $I$ is proper, Nakayama's lemma yields $A=0$, a contradiction. Hence $I=R$, which implies $B=0$, again a contradiction.
\end{proof}
\begin{corollary}
Let $k$ be a field and $V$ a $k$-vector space. Then $V$ is an IMM-module if and only if $\dim_k V\leq 1$.
\end{corollary}
\begin{proof}
The only ideals of $k$ are $0$ and $k$. If $\dim_k V\geq2$, a projection onto a one-dimensional subspace has a nonzero proper image, which is neither $0$ nor $V$. Conversely, if $\dim_k V\leq1$, every subspace is an ideal multiple of $V$.
\end{proof}
\begin{theorem}
Let $R$ be a principal ideal domain and $M$ a finitely generated $R$-module. Then the following conditions are equivalent:
\begin{enumerate}
\item[(i)] $M$ is an IMM-module;
\item[(ii)] $M$ is a multiplication module;
\item[(iii)] $M$ is cyclic.
\end{enumerate}
\end{theorem}
\begin{proof}
$(i)\Rightarrow(iii)$ By the structure theorem over a PID, write $M=R^r\oplus R/(d_1)\oplus\cdots\oplus R/(d_t)$, where the $d_i$ are nonzero nonunits and $d_i\mid d_{i+1}$. If $r\geq2$, there is a nonzero homomorphism between two free summands, contrary to Proposition~2.5. If $r\geq1$ and $t\geq1$, the quotient map from a free summand to $R/(d_1)$ gives the same contradiction. Finally, if $t\geq2$, the divisibility $d_1\mid d_2$ gives a nonzero canonical map $R/(d_2)\to R/(d_1)$, again contradicting Proposition~2.5. Thus at most one nonzero cyclic summand occurs, and $M$ is cyclic (including the zero module).

$(iii)\Rightarrow(ii)$ follows from Example~1.4(a) and its proof, and $(ii)\Rightarrow(i)$ follows from Proposition~1.3.
\end{proof}

\section{Direct sums and localization}
\subsection{Direct sums}
The vanishing of cross homomorphisms is necessary for a direct sum to be IMM, but it does not by itself ensure that component images can be represented by a single ideal of $R$. The next theorem identifies the additional condition: each summand must be generated by an ideal that annihilates all other summands. No finiteness assumption is needed.
\begin{theorem}\label{thm:arbitrarysum}
Let $M=\bigoplus_{i\in\Lambda}M_i$ be an arbitrary direct sum of $R$-modules. The following conditions are equivalent:
\begin{enumerate}
\item[(i)] $M$ is IMM;
\item[(ii)] each $M_i$ is IMM and $\operatorname{Ann}_R(\bigoplus_{j\ne i}M_j)M_i=M_i$ for every $i\in\Lambda$;
\item[(iii)] each $M_i$ is IMM and there exist ideals $S_i$ of $R$ such that $S_iM_i=M_i$ and $S_iM_j=0$ whenever $j\ne i$.
\end{enumerate}
\end{theorem}
\begin{proof}
Put $A_i=\operatorname{Ann}_R(\bigoplus_{j\ne i}M_j)$. If $M$ is IMM, the projection onto $M_i$ gives $M_i=I_iM$ for some ideal $I_i\subseteq A_i$, so $A_iM_i=M_i$. Each summand is IMM by Proposition~2.4. This proves (i)$\Rightarrow$(ii), and (ii)$\Rightarrow$(iii) follows by taking $S_i=A_i$.

Assume (iii). As in \cite[Theorem~5.1]{KM}, $f(M_i)=f(S_iM_i)\subseteq S_iM=M_i$ for every $f\in\End_R(M)$. Choose $I_i$ with $f(M_i)=I_iM_i$ and put $J=\sum_i I_iS_i$. Here the sum of ideals consists of finite sums, even when $\Lambda$ is infinite. For a fixed $k$, all terms $I_iS_iM_k$ with $i\ne k$ vanish, while $I_kS_kM_k=I_kM_k$. Thus $JM_k=I_kM_k=f(M_k)$. Since every element of $M$ has finite support and $f$ preserves each summand, $JM=\bigoplus_k JM_k=\bigoplus_k f(M_k)=f(M)$.
\end{proof}

For finitely generated summands, the determinant trick converts this ideal condition into comaximality of annihilators. In particular, only one of the two summands needs to be finitely generated.

Recall the determinant trick: if a finitely generated module $L$ satisfies $IL=L$, choose generators $x_1,\ldots,x_n$ and write $x_i=\sum_j c_{ij}x_j$ with $c_{ij}\in I$. The adjugate identity for $I_n-C$, where $C=(c_{ij})$, shows that $\det(I_n-C)$ annihilates each generator. Reduction modulo $I$ gives $\det(I_n-C)\equiv1\pmod I$. Thus some $r\in I$ satisfies $(1-r)L=0$. In particular, if $L$ is faithful, then $I=R$. If $I$ lies in the Jacobson radical of $R$, then $1-r$ is a unit and $L=0$. The latter observation is Nakayama's lemma in the form used here.

\begin{corollary}\label{thm:sum}
Let $M=A\oplus B$, where at least one of $A$ and $B$ is finitely generated. Then $M$ is an IMM-module if and only if $A$ and $B$ are IMM-modules and $\operatorname{Ann}_R(A)+\operatorname{Ann}_R(B)=R$.
\end{corollary}
\begin{proof}
Suppose $M$ is IMM and, without loss of generality, $A$ is finitely generated. Theorem~\ref{thm:arbitrarysum} gives that both summands are IMM and that $IA=A$, $IB=0$ for some ideal $I$. Choose generators $a_1,\ldots,a_n$ of $A$. If $A=0$, the conclusion is immediate. Otherwise, write $a_i=\sum_j c_{ij}a_j$ with $c_{ij}\in I$. Multiplication by the adjugate of $I_n-(c_{ij})$ shows that its determinant annihilates $A$. This determinant has the form $1-r$ with $r\in I$. Since $IB=0$, we have $r\in\operatorname{Ann}_R(B)$ and $1-r\in\operatorname{Ann}_R(A)$. Hence $\operatorname{Ann}_R(A)+\operatorname{Ann}_R(B)=R$. Conversely, comaximality gives $\operatorname{Ann}_R(B)A=A$ and $\operatorname{Ann}_R(A)B=B$, so Theorem~\ref{thm:arbitrarysum} applies.
\end{proof}
\begin{corollary}
A finite direct sum of finitely generated modules is IMM if and only if its summands are IMM and their annihilators are pairwise comaximal.
\end{corollary}
\begin{proof}
Apply Corollary~\ref{thm:sum} inductively, using the fact that an ideal comaximal with each of finitely many ideals is comaximal with their intersection.
\end{proof}

\begin{corollary}\label{cor:infsum}
Let $M=\bigoplus_{i\in\Lambda}M_i$, where each $M_i$ is finitely generated. Then $M$ is IMM if and only if each $M_i$ is IMM and
\[
\operatorname{Ann}_R(M_i)+\bigcap_{j\ne i}\operatorname{Ann}_R(M_j)=R
\quad(i\in\Lambda).
\]
\end{corollary}
\begin{proof}
Apply Corollary~\ref{thm:sum} to the decomposition $M=M_i\oplus\bigoplus_{j\ne i}M_j$ for necessity. Conversely, the displayed equality implies that $S_i=\bigcap_{j\ne i}\operatorname{Ann}_R(M_j)$ satisfies $S_iM_i=M_i$. Since $S_iM_j=0$ for $j\ne i$, Theorem~\ref{thm:arbitrarysum} gives the conclusion.
\end{proof}

\begin{example}
Pairwise comaximality of the annihilators is not sufficient for infinite direct sums. Consider the $\mathbb Z$-module $M=\bigoplus_{p\text{ prime}}\mathbb Z/p\mathbb Z$. Each summand is cyclic and hence IMM, and the annihilators $p\mathbb Z$ are pairwise comaximal. However, for every prime $p$, the intersection $\bigcap_{q\ne p,\ q\text{ prime}}q\mathbb Z$ is zero, since no nonzero integer is divisible by infinitely many primes. Thus the condition of Corollary~\ref{cor:infsum} fails, and $M$ is not IMM.
\end{example}

\subsection{Localization}
Localization of an ideal multiple is always an ideal multiple. The difficulty in passing the IMM-property to a localization is that the localized module may have endomorphisms not obtained by localizing global endomorphisms. Finite presentation resolves this difficulty. In the reverse direction, finite generation suffices because the image of a fixed global endomorphism can be tested locally.

For a multiplicatively closed set $S$, write $S^{-1}M$ for the module of fractions $x/s$, with $x/s=y/t$ precisely when $v(tx-sy)=0$ for some $v\in S$. For a prime ideal $\mathfrak p$, the notation $M_{\mathfrak p}$ means localization at $R\setminus\mathfrak p$. Localization is exact, and a module is zero if all its maximal localizations are zero: a nonzero element has a proper annihilator contained in some maximal ideal and survives at that localization.

Recall that an $R$-module $M$ is finitely presented if there exists an exact sequence
\[
R^a\xrightarrow{\varphi} R^b\xrightarrow{\pi} M\longrightarrow 0,
\]
where $a,b$ are nonnegative integers and $R^a$, $R^b$ are finite free modules. Here $b$ is the number of chosen generators of $M$, and $a$ is the number of chosen generators of the module of relations among them.

Applying the left exact contravariant functor $\Hom_R(-,M)$ gives an exact sequence
\[
0\longrightarrow \End_R(M)\longrightarrow M^b
\xrightarrow{\varphi^*} M^a,
\]
where $M^n$ denotes the direct sum of $n$ copies of $M$ (with $M^0=0$). Indeed, a homomorphism from $R^n$ to $M$ is uniquely determined by the images of the $n$ canonical basis vectors, so $\Hom_R(R^n,M)\cong M^n$. The map $\varphi^*$ is induced by precomposition with $\varphi$.

Localization is exact and commutes with finite direct sums. Localizing the last sequence therefore identifies $S^{-1}\End_R(M)$ with the kernel of the localized map $(S^{-1}M)^b\to(S^{-1}M)^a$. Applying the same Hom argument to the localized presentation identifies this kernel with $\End_{S^{-1}R}(S^{-1}M)$. Thus we obtain the natural isomorphism $S^{-1}\End_R(M)\cong\End_{S^{-1}R}(S^{-1}M)$. This explains the finite presentation hypothesis in the forward implication below.

\begin{theorem}\label{thm:local}
Let $M$ be finitely generated. Consider the following conditions:
\begin{enumerate}
\item[(i)] $M$ is IMM;
\item[(ii)] $S^{-1}M$ is IMM over $S^{-1}R$ for every multiplicatively closed set $S$;
\item[(iii)] $M_{\mathfrak m}$ is IMM over $R_{\mathfrak m}$ for every maximal ideal $\mathfrak m$.
\end{enumerate}
Then $(ii)\Rightarrow(iii)\Rightarrow(i)$. If, in addition, $M$ is finitely presented, all three conditions are equivalent.
\end{theorem}
\begin{proof}
$(i)\Rightarrow(ii)$ Assume $M$ is finitely presented. By the endomorphism localization isomorphism used in \cite[Theorem~6.1]{KM}, every endomorphism of $S^{-1}M$ has the form $s^{-1}f_S$, where $f\in\End_R(M)$ and $s\in S$. If $f(M)=IM$, exactness of localization gives $\operatorname{Im}(s^{-1}f_S)=(S^{-1}I)(S^{-1}M)$.

$(ii)\Rightarrow(iii)$ is immediate.

$(iii)\Rightarrow(i)$ Let $N=f(M)$ for $f\in\End_R(M)$ and put $I=(N:_R M)$. We claim that $I_{\mathfrak m}=(N_{\mathfrak m}:_{R_{\mathfrak m}}M_{\mathfrak m})$. If $a\in I$ and $s\notin\mathfrak m$, then $(a/s)(x/t)=ax/(st)\in N_{\mathfrak m}$ for every $x/t\in M_{\mathfrak m}$. This proves the first inclusion. For the reverse inclusion, let $a/s$ belong to the right-hand side and let $x_1,\ldots,x_t$ generate $M$. For each $i$, there exists $u_i\notin\mathfrak m$ such that $u_i ax_i\in N$. Thus, for $u=\prod_i u_i$, we have $uaM\subseteq N$, so $ua\in I$ and $a/s=ua/(us)\in I_{\mathfrak m}$. Since $N_{\mathfrak m}=\operatorname{Im}f_{\mathfrak m}$, Proposition~1.2 yields $N_{\mathfrak m}=(IM)_{\mathfrak m}$ for every maximal ideal $\mathfrak m$. Since $IM\subseteq N$, exactness gives $(N/IM)_{\mathfrak m}=0$ at every maximal ideal. The local criterion for the zero module gives $N/IM=0$, hence $N=IM$.
\end{proof}
\begin{corollary}
For a finite product $R=\prod_{i=1}^t R_i$, an $R$-module $M$ is IMM if and only if each $e_iM$ is IMM over $R_i$, where $e_i$ are the canonical central idempotents.
\end{corollary}
\begin{proof}
The decomposition $M=\bigoplus_i e_iM$ identifies endomorphisms and ideals with their componentwise counterparts.
\end{proof}

\section{Projective modules and integral domains}
Over a domain, every nonzero ideal becomes the unit ideal in the fraction field. Thus a nonzero ideal multiple of a module has the same rank as the module. The construction of an endomorphism of rank one then provides a strong restriction on finitely generated IMM-modules.
Let $K=\operatorname{Frac}(R)$ for a domain $R$. The rank of $M$ is $\dim_K(K\otimes_R M)$; a module is torsion-free if $rx=0$ with $r\ne0$ implies $x=0$. A fractional ideal is an $R$-submodule $A$ of $K$ such that $cA\subseteq R$ for some nonzero $c\in R$. It is invertible if $AB=R$ for a fractional ideal $B$. A domain is integrally closed if every element of $K$ satisfying a monic polynomial over $R$ belongs to $R$. A valuation domain is a domain whose ideals are linearly ordered by inclusion. A Pr\"ufer domain is a domain in which every nonzero finitely generated ideal is invertible; equivalently, its maximal localizations are valuation domains \cite{gilmer}.

\begin{theorem}\label{thm:rank}
Let $R$ be an integral domain and $M$ a finitely generated IMM-module of positive rank. Then $\operatorname{rank}_R(M)=1$.
\end{theorem}
\begin{proof}
As in \cite[Theorem~7.1]{KM}, a nonzero linear functional on $K\otimes_R M$, where $K=\operatorname{Frac}(R)$, yields a nonzero map $g:M\to R$ as follows. If $\ell:K\otimes_R M\to K$ is nonzero and $x_1,\ldots,x_n$ generate $M$, choose a nonzero $c\in R$ with $c\ell(1\otimes x_i)\in R$ for every $i$. Then $g(x)=c\ell(1\otimes x)$ takes values in $R$ and is nonzero, since the $1\otimes x_i$ span $K\otimes_R M$. Choose a nontorsion element $x\in M$. The map $f:M\to M$, $f(m)=g(m)x$, is $R$-linear. Its image is $g(M)x$, where $g(M)$ is a nonzero ideal of $R$. Since $x$ is nontorsion, the map $g(M)\to g(M)x$, $r\mapsto rx$, is an isomorphism. Every nonzero ideal of a domain has rank one, so $f(M)$ has rank one. Since $M$ is IMM, $f(M)=IM$ for a nonzero ideal $I$. Localizing at $R\setminus\{0\}$ gives $K\otimes_R f(M)=K\otimes_R M$ under the natural inclusion. Thus $M$ has rank one.
\end{proof}

\begin{theorem}
A finitely generated projective module is IMM if and only if it is a multiplication module, equivalently, its local rank is at most one at every maximal ideal.
\end{theorem}
\begin{proof}
A finitely generated projective module is finitely presented and locally free. By Theorem~\ref{thm:local} and the local indecomposability result, an IMM-module has local rank at most one. Conversely, suppose that the local rank is at most one and let $N\subseteq M$. For each maximal ideal $\mathfrak m$, the module $M_{\mathfrak m}$ is either zero or isomorphic to $R_{\mathfrak m}$. In the latter case, $N_{\mathfrak m}$ corresponds to an ideal of $R_{\mathfrak m}$, so $N_{\mathfrak m}=(N_{\mathfrak m}:_{R_{\mathfrak m}}M_{\mathfrak m})M_{\mathfrak m}$; the equality also holds in the zero case. Put $I=(N:_R M)$. The colon localization identity used in Theorem~\ref{thm:local} gives $N_{\mathfrak m}=(IM)_{\mathfrak m}$. Hence $N/IM$ vanishes at every maximal localization and $N=IM$. Thus $M$ is a multiplication module, and therefore IMM.
\end{proof}
\begin{theorem}
Let $R$ be a Pr\"ufer domain and $M$ a finitely presented module. Then $M$ is IMM if and only if $M$ is a multiplication module.
\end{theorem}
\begin{proof}
Suppose $M$ is IMM. By Theorem~\ref{thm:local}, each $M_{\mathfrak m}$ is IMM. Over the valuation domain $R_{\mathfrak m}$, every finitely presented module is a finite direct sum of cyclic modules (see \cite[Theorem~7.5]{KM}). By Theorem~3.1, $M_{\mathfrak m}$ is cyclic or zero. Let $N\subseteq M$ and put $I=(N:_R M)$. Every cyclic module is a multiplication module, since its submodules correspond to ideals containing the annihilator of a generator. Hence $N_{\mathfrak m}=(N_{\mathfrak m}:_{R_{\mathfrak m}}M_{\mathfrak m})M_{\mathfrak m}=I_{\mathfrak m}M_{\mathfrak m}$, where the last equality follows from the colon identity proved in Theorem~\ref{thm:local}. Therefore $(N/IM)_{\mathfrak m}=0$ for every maximal ideal $\mathfrak m$, and $N=IM$. Thus $M$ is a multiplication module. The converse is immediate.
\end{proof}
\begin{theorem}
Let $R$ be an integrally closed domain and $M$ a nonzero finitely generated torsion-free module. Then $M$ is IMM if and only if $\operatorname{rank}_R(M)=1$.
\end{theorem}
\begin{proof}
Necessity follows from Theorem~\ref{thm:rank}. Conversely, suppose that $M$ has rank one. Since $M$ is torsion-free, it embeds in $K\otimes_R M\cong K$. Choose a $K$-linear isomorphism $K\otimes_R M\to K$ and denote the image of $M$ by $A$. If $x_1,\ldots,x_n$ generate $A$, write $x_i=b_i/c_i$ with $b_i,c_i\in R$ and $c_i\ne0$. Then $c=c_1\cdots c_n$ satisfies $cA\subseteq R$. Thus $A$ is a finitely generated fractional ideal, and we may identify $M$ with $A$.

Every $f\in\End_R(M)$ extends to a $K$-linear endomorphism of $K$, hence is multiplication by some $q\in K$. In particular, $qM\subseteq M$. Let $x_1,\ldots,x_n$ generate $M$ and write $qx_i=\sum_j c_{ij}x_j$, with $c_{ij}\in R$. The adjugate identity applied to $qI_n-C$ shows that $\det(qI_n-C)x_i=0$ for all $i$. Since at least one $x_i$ is nonzero in $K$, we obtain $\det(qI_n-C)=0$. The polynomial $\det(TI_n-C)$ is monic with coefficients in $R$, so $q$ is integral over $R$. As $R$ is integrally closed, $q\in R$. Therefore $f(M)=(q)M$, proving the assertion.
\end{proof}
\begin{corollary}
Over a Noetherian integrally closed domain, every nonzero ideal is IMM. Such an ideal is a multiplication module if and only if it is invertible.
\end{corollary}
\begin{proof}
The first assertion follows from the theorem. A finitely generated multiplication module over a local ring is cyclic: if $M=\sum Rx_i$ and $Rx_i=I_iM$, then $M=(\sum I_i)M$, so Nakayama's lemma forces some $I_i=R$. Apply this to each localization of the ideal. A nonzero finitely generated locally principal ideal in a domain is invertible. Conversely an invertible ideal $A$ satisfies $N=(NA^{-1})A$ for each submodule $N\subseteq A$.
\end{proof}

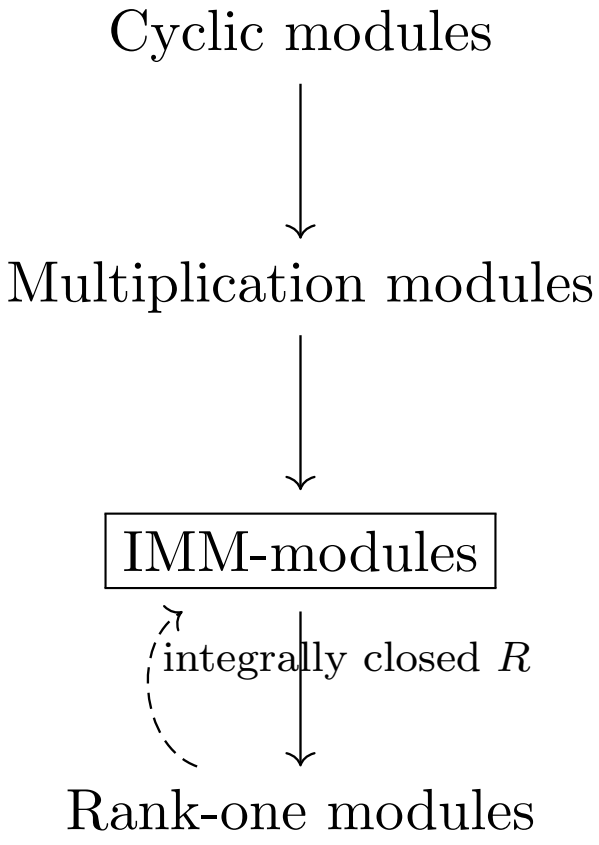
\begin{figure}[htbp]
\centering
\begin{tikzcd}[row sep=large]
\text{Cyclic modules} \arrow[d] \\
\text{Multiplication modules} \arrow[d] \\
\boxed{\text{IMM-modules}} \arrow[d] \\
\text{Rank-one modules} \arrow[u,bend left=65,dashed,"\text{integrally closed }R"']
\end{tikzcd}
\caption{Nonzero finitely generated torsion-free modules over a domain $R$. The dashed implication requires $R$ to be integrally closed.}
\label{fig:domains}
\end{figure}
The implications in Figure~\ref{fig:domains} follow from the preceding results. Over a PID all four conditions are equivalent. Over a Pr\"ufer domain, the multiplication and IMM properties are equivalent for finitely presented modules.

\subsection{Rank-one modules over nonnormal domains}

\begin{example}\label{ex:cusp_KM_not_IMM}
Let $R=k[t^2,t^3]\subseteq k[t]$ and $A=(t^2,t^3)=t^2k[t]$. Multiplication by $t$ defines an $R$-endomorphism of $A$ with image $t^3k[t]$. If $tA=IA$ for an ideal $I$ of $R$, then $I$ must be contained in $(t^2,t^3)$: otherwise some element of $I$ has nonzero constant term, and its product with $t^2$ has a nonzero term of degree two. But then $IA\subseteq t^4k[t]$, which cannot contain $t^3$. Hence $A$ is not IMM. This shows that the integral closedness hypothesis in Theorem~5.4 cannot be omitted in general. On the other hand, $A$ is a torsion-free module of rank one, so it is KM and Rickart by \cite[Proposition~4.6]{KM}.
\end{example}

\begin{theorem}\label{thm:prufercharacter}
Let $R$ be an integrally closed domain. The following conditions are equivalent:
\begin{enumerate}
\item[(i)] $R$ is a Pr\"ufer domain.
\item[(ii)] Every finitely generated torsion-free IMM-module is a multiplication module.
\item[(iii)] Every nonzero two-generated ideal of $R$ is a multiplication module.
\end{enumerate}
\end{theorem}
\begin{proof}
$(i)\Rightarrow(ii)$ By Theorem~\ref{thm:rank}, every nonzero finitely generated torsion-free IMM-module is isomorphic to a nonzero finitely generated ideal of $R$. Such an ideal is invertible and hence is a multiplication module.

$(ii)\Rightarrow(iii)$ By Theorem~5.4, every nonzero two-generated ideal is IMM. Apply (ii).

$(iii)\Rightarrow(i)$ By the local cyclicity argument in Corollary~5.5, every nonzero two-generated ideal is invertible. Hence $R$ is a Pr\"ufer domain \cite{gilmer}.
\end{proof}

\noindent The implication (iii) $\Rightarrow$ (i) in Theorem~\ref{thm:prufercharacter} holds over arbitrary domains.\par

\begin{theorem}\label{thm:rankonecriterion}
Let $R$ be a domain, $A$ a nonzero finitely generated fractional ideal of $R$, and $B=(A:A)=\{q\in\operatorname{Frac}(R):qA\subseteq A\}$. Then $A$ is IMM over $R$ if and only if every principal ideal of $B$ is extended from $R$, that is, $qB=(qB\cap R)B$ for every $q\in B$.
\end{theorem}
\begin{proof}
Every endomorphism of $A$ is multiplication by an element of $B$. Recall that the extension of an ideal $I$ of $R$ to $B$ is $IB$, the ideal generated by $I$ in $B$. The contraction of an ideal $J$ of $B$ is $J\cap R$. If $J=IB$, then $I\subseteq J\cap R$ and consequently $J=(J\cap R)B$. Conversely, this equality expresses $J$ as an extended ideal. The theorem applies this observation to principal ideals of $B$. Suppose that $A$ is IMM and let $0\ne q\in B$. Write $qA=IA$ for an ideal $I$ of $R$. For $r\in I$, we have $rA\subseteq IA=qA$, so $(q^{-1}r)A\subseteq A$. Thus $q^{-1}I\subseteq B$ and $(q^{-1}IB)A=A$. The module $A$ is faithful and finitely generated over $B$. Indeed, any finite generating set of $A$ over $R$ also generates $A$ over $B$, and faithfulness follows from the fact that $A$ is a nonzero submodule of the fraction field of $R$. By the determinant trick, $q^{-1}IB=B$, so $qB=IB$. Since $I\subseteq qB\cap R$, we obtain $qB=(qB\cap R)B$. The equality for $q=0$ is immediate.

Conversely, suppose that $qB=(qB\cap R)B$ for every $q\in B$. Since $BA=A$, we have $qA=(qB\cap R)A$. Thus $A$ is IMM.
\end{proof}

\begin{corollary}
Let $R$ be a domain and $A$ a nonzero finitely generated fractional ideal. If $B=(A:A)$ is local and its maximal ideal is contained in $R$, then $A$ is IMM.
\end{corollary}
\begin{proof}
If $q\in B$ is a unit, then $qB=B=RB$. Otherwise $q\in R$ and $qB$ is extended from $R$. Apply Theorem~\ref{thm:rankonecriterion}.
\end{proof}

\begin{example}
Let $k\subsetneq L$ be a finite field extension, $V=L[[t]]$, and $R=k+tV$. The element $\lambda\in L\setminus k$ is integral over $R$ and belongs to its fraction field, since $\lambda=(t\lambda)/t$. Hence $R$ is not integrally closed. The ideal $A=tV$ is finitely generated over $R$ (use a $k$-basis of $L$ multiplied by $t$). We have $(A:A)=V$, whose maximal ideal $tV$ is contained in $R$. Thus $A$ is IMM by the preceding corollary, although $(A:A)\ne R$.
\end{example}

\section{Artinian local rings and noncyclic examples}
The rank argument does not apply to modules over Artinian local rings. Instead, the top $M/\mathfrak mM$ and the socle $\operatorname{Soc}(M)=(0:_M\mathfrak m)$ control many endomorphisms. Here the socle is the sum of all simple submodules. Maps from the top into the socle produce endomorphisms with prescribed simple images.
\begin{theorem}
Let $(R,\mathfrak m)$ be an Artinian local ring and $M$ a nonzero finitely generated IMM-module. Every simple submodule $L$ of $M$ has the form $IM$ for some ideal $I\subseteq\mathfrak m$, unless $M$ is simple.
\end{theorem}
\begin{proof}
A nonzero linear functional on $M/\mathfrak mM$ over $R/\mathfrak m$, composed with the quotient map and an isomorphism from $R/\mathfrak m$ onto $L$, gives an endomorphism with image $L$. Apply the IMM-property. If $L\ne M$, the representing ideal is proper.
\end{proof}
\begin{corollary}\label{cor:principal-local}
Let $(R,\mathfrak m)$ be Artinian local with principal maximal ideal. Every finitely generated IMM-module is cyclic.
\end{corollary}
\begin{proof}
Such a ring is a principal ideal ring whose ideals are powers of $\mathfrak m$. Finite matrices over it admit diagonal reduction: choose a nonzero entry generating the largest ideal among the entries and move it to the first diagonal position. It divides every other entry, so elementary row and column operations clear its column and row. Repeating on the remaining submatrix gives a diagonal matrix. Hence finitely generated modules (which are finitely presented) decompose into cyclic modules. Local indecomposability gives the conclusion.
\end{proof}
\begin{theorem}\label{thm:matrix}
Let $k$ be a field and $U,W$ nonzero finite-dimensional $k$-vector spaces. Set $H=\Hom_k(U,W)$ and $R=k\ltimes H$, with multiplication $(a,h)(b,g)=(ab,ag+bh)$. Give $M=U\oplus W$ the action $(a,h)(u,w)=(au,aw+h(u))$. Then $M$ is IMM and $\End_R(M)$ is the image of the scalar action of $R$. Moreover, $M$ is cyclic if and only if $\dim_k U=1$.
\end{theorem}
\begin{proof}
The given action is associative: for $(a,h),(b,g)\in R$ and $(u,w)\in M$, both successive scalar multiplication and multiplication by $(ab,ag+bh)$ give $(abu,abw+ag(u)+bh(u))$. The identity $(1,0)$ acts as the identity on $M$. Thus $M$ is an $R$-module.

Identify $W$ with $0\oplus W$ and $H$ with $0\ltimes H$. Then $HM=W$: every $w\in W$ is $h(u)$ for a suitable $h\in H$ and a fixed nonzero $u\in U$. Any $R$-endomorphism $f$ is $k$-linear and preserves $HM=W$. Consequently, there exist $k$-linear maps $A:U\to U$, $C:U\to W$ and $D:W\to W$ such that $f(u,w)=(Au,Cu+Dw)$.

For $h\in H$, the equality $f((0,h)(u,w))=(0,h)f(u,w)$ gives $(0,Dh(u))=(0,h(Au))$. Hence $Dh=hA$ for every $h\in H$. Choose a nonzero functional $\ell\in U^*$ and $u_0\in U$ with $\ell(u_0)=1$. For any $w_0\in W$, take $h(u)=\ell(u)w_0$. Evaluating $Dh=hA$ at $u_0$ yields $Dw_0=\ell(Au_0)w_0$. Thus $D=a\operatorname{id}_W$, where $a=\ell(Au_0)\in k$.

Now for every functional $\eta\in U^*$ and a fixed nonzero $w_0\in W$, apply the same identity to $h(u)=\eta(u)w_0$. We obtain $\eta(Au)=a\eta(u)$ for every $u\in U$. Since linear functionals separate points, $A=a\operatorname{id}_U$. Therefore $f(u,w)=(au,aw+C(u))=(a,C)(u,w)$, proving that every endomorphism is scalar. In particular, $f(M)=R(a,C)M$ and $M$ is IMM.

The ring $R$ is local: $(a,h)$ is invertible exactly when $a\ne0$, with inverse $(a^{-1},-a^{-2}h)$. Its maximal ideal is $\mathfrak m=0\ltimes H$ and $\mathfrak m^2=0$. Since $\mathfrak mM=W$, we have $M/\mathfrak mM\cong U$. Nakayama's lemma shows that the minimal number of generators of $M$ equals $\dim_k U$, giving the cyclicity assertion.
\end{proof}
\begin{example}\label{ex:noncyclic}
Take $U=k^2$ and $W=k$. The ring in Theorem~\ref{thm:matrix} is isomorphic to $R=k[X,Y]/(X,Y)^2$. Write $x,y$ for the residue classes of $X,Y$. With a basis $u_1,u_2,w$ of $M$, the action is given by $xu_1=w$, $yu_2=w$ and $xu_2=yu_1=xw=yw=0$. Every endomorphism has matrix
\[
\begin{pmatrix}a&0&0\\0&a&0\\b&c&a\end{pmatrix},\qquad a,b,c\in k,
\]
which is multiplication by $a+bx+cy$. If $a\ne0$, its image is $M$. If $a=0$ and $(b,c)\ne(0,0)$, its image is $kw=\mathfrak mM$; otherwise its image is zero. All these images are ideal multiples of $M$. The action is faithful, since the zero matrix forces $a=b=c=0$. Moreover, $M/\mathfrak mM$ has dimension two, so $M$ is not cyclic and hence not a multiplication module.
\end{example}

\begin{corollary}
If $\End_R(M)$ is a division ring, then $M$ is IMM.
\end{corollary}
\begin{proof}
Every nonzero endomorphism is invertible, so its image is $M$.
\end{proof}

\begin{remark} Corollary~\ref{cor:principal-local} shows that finitely generated IMM-modules over Artinian local rings with principal maximal ideal are cyclic. Example~\ref{ex:noncyclic} shows that this conclusion fails for Artinian local rings whose maximal ideal is not principal, even when the maximal ideal is square-zero. \end{remark}

\subsection{Socles and endomorphism rings}
The preceding example has only three possible endomorphic images. More generally, over a local ring every proper endomorphic image of an IMM-module is contained in $\mathfrak mM$. When $\mathfrak m^2=0$, this submodule is semisimple, allowing us to reduce the study of proper images to the study of subspaces.
\begin{theorem}\label{thm:soc}
Let $(R,\mathfrak m)$ be an Artinian local ring and $M$ a nonsimple nonzero finitely generated IMM-module. Then $\operatorname{Soc}(M)\subseteq\mathfrak mM$, and every submodule of $\operatorname{Soc}(M)$ is of the form $IM$ for an ideal $I\subseteq\mathfrak m$. If $\mathfrak m^2=0$, then $\operatorname{Soc}(M)=\mathfrak mM$.
\end{theorem}
\begin{proof}
Every simple submodule $L$ is an endomorphic image: compose a surjection $M\to R/\mathfrak m$ with an isomorphism onto $L$. Thus $L=I_LM$ with $I_L\subseteq\mathfrak m$. Every submodule $N$ of the socle is a sum of simple submodules, so $N=(\sum_{L\subseteq N}I_L)M$, where the sum runs over simple submodules of $N$. In particular, $\operatorname{Soc}(M)\subseteq\mathfrak mM$. If $\mathfrak m^2=0$, the reverse inclusion follows from $\mathfrak m(\mathfrak mM)=0$.
\end{proof}
\begin{theorem}\label{thm:squarezero}
Let $(R,\mathfrak m)$ be an Artinian local ring with $\mathfrak m^2=0$ and $M$ a nonzero finitely generated module. Then $M$ is IMM if and only if:
\begin{enumerate}
\item[(i)] every noninvertible endomorphism $f$ satisfies $f(M)\subseteq\mathfrak mM$;
\item[(ii)] every submodule of $\mathfrak mM$ is of the form $IM$ for some ideal $I$ of $R$.
\end{enumerate}
\end{theorem}
\begin{proof}
Suppose that $M$ is IMM. Since $M$ has finite length, a noninvertible endomorphism is not surjective. Thus $f(M)=IM$ for a proper ideal $I\subseteq\mathfrak m$. Condition (ii) follows from Theorem~\ref{thm:soc} when $M$ is nonsimple, and is immediate otherwise. Conversely, invertible endomorphisms have image $RM$, while (i) and (ii) give the required representation for all other endomorphisms.
\end{proof}
\begin{corollary}
Under the hypotheses of Theorem~\ref{thm:squarezero}, if $M$ is IMM, then the Jacobson radical of $E=\End_R(M)$ is $J(E)=\{f\in E:f(M)\subseteq\mathfrak mM\}$ and $J(E)^2=0$.
\end{corollary}
\begin{proof}
The indicated set is a two-sided ideal $D$. Each $f\in D$ vanishes on $\mathfrak mM$, since $f(\mathfrak mM)=\mathfrak mf(M)=0$. Hence $D^2=0$. By Theorem~\ref{thm:squarezero}, every element outside $D$ is invertible. Therefore $E/D$ is a division ring and $D=J(E)$.
\end{proof}

\subsection{The radical of the endomorphism ring}
The description of the radical extends beyond the square-zero case.
\begin{theorem}\label{thm:radgeneral}
Let $(R,\mathfrak m)$ be Artinian local and let $M$ be a nonzero finitely generated IMM-module. Put $E=\End_R(M)$ and suppose that $\mathfrak m^tM=0$. Then
$J(E)=\{f\in E:f(M)\subseteq\mathfrak mM\}$ and $J(E)^t=0$. Moreover, $E/J(E)$ acts faithfully on $M/\mathfrak mM$ as a division ring.
\end{theorem}
\begin{proof}
Put $D=\{f\in E:f(M)\subseteq\mathfrak mM\}$. Since $\mathfrak mM$ is fully invariant, $D$ is a two-sided ideal. For $f\in D$ and $i\geq0$, we have $f(\mathfrak m^iM)=\mathfrak m^if(M)\subseteq\mathfrak m^{i+1}M$. Consequently, a product of $t$ elements of $D$ annihilates $M$, so $D^t=0$.

If $f$ is not invertible, then it is not surjective, since $M$ has finite length. Write $f(M)=IM$. The ideal $I$ must be proper and hence $I\subseteq\mathfrak m$. Thus $f\in D$. Conversely, no element of $D$ is surjective, by Nakayama's lemma. It follows that every nonzero element of $E/D$ is invertible. Since $D$ is nilpotent, $D\subseteq J(E)$, and since $E/D$ is a division ring, $J(E)\subseteq D$. Finally, $D$ is precisely the kernel of the natural action on $M/\mathfrak mM$.
\end{proof}
\begin{corollary}
Under the hypotheses of Theorem~\ref{thm:radgeneral}, we have $E/J(E)\cong k$, where $k=R/\mathfrak m$.
\end{corollary}
\begin{proof}
Every simple submodule of $M$ is an endomorphism image and hence fully invariant. Thus each endomorphism preserves every line of the nonzero $k$-vector space $\operatorname{Soc}(M)$ and acts on it as a scalar. Indeed, if $v,w$ are independent socle elements with $f(v)=av$ and $f(w)=bw$, invariance of $k(v+w)$ gives $a=b$. Comparing basis vectors shows that the scalar is independent of the vector; the one-dimensional case is immediate. Restriction therefore defines a ring homomorphism $\theta:E\to k$, which is surjective because multiplication by any lift in $R$ of an element of $k$ induces that scalar on the socle.

If $f\in\ker\theta$, then $f$ vanishes on $\operatorname{Soc}(M)$. Since $M$ is nonzero and has finite length, $\operatorname{Soc}(M)\ne0$. Thus $f$ is not injective and hence is not invertible. By Theorem~\ref{thm:radgeneral} and its proof, $f\in J(E)$. Conversely, if $f\in J(E)$, then $f$ is nilpotent by the same theorem. Hence $\theta(f)$ is nilpotent in the field $k$, so $\theta(f)=0$. Therefore $\ker\theta=J(E)$. Since $\theta$ is surjective, the first isomorphism theorem gives $E/J(E)\cong k$.
\end{proof}

\subsection{A linear algebra criterion in the square-zero case}
Let $R=k\ltimes H$, where $H$ is a finite-dimensional $k$-vector space with zero multiplication. For a finite-dimensional $R$-module $M$, put $W=HM$ and choose a $k$-linear complement $U$ of $W$. The action of $H$ is determined by a linear map $\rho:H\to\Hom_k(U,W)$. Put $T=\rho(H)$. By construction, the images of the maps in $T$ span $W$. Indeed, $H^2=0$ implies $HW=0$, so the action of $h\in H$ on $M$ is determined by its restriction to $U$. Conversely, any such family of linear maps defines an action by $(a,h)(u,w)=(au,aw+\rho(h)(u))$. Thus the module structure can be studied through the subspace $T$ of rectangular matrices. The two conditions below distinguish the behavior of endomorphisms on the top from the ideal multiples contained in the radical.

\begin{theorem}\label{thm:linearcriterion}
Let $R=k\ltimes H$, where $H$ is a finite-dimensional $k$-vector space with zero multiplication, and let $M$ be a finite-dimensional $R$-module. Put $W=HM\ne0$ and choose a $k$-linear complement $U$ of $W$ in $M$. Let $\rho:H\to\Hom_k(U,W)$ be given by $\rho(h)(u)=hu$ and put $T=\rho(H)$. Then $M$ is IMM if and only if the following conditions hold:
\begin{enumerate}
\item[(i)] every nonzero pair $(A,D)\in\End_k(U)\times\End_k(W)$ satisfying $Dh=hA$ for all $h\in T$ has both $A$ and $D$ invertible;
\item[(ii)] for every one-dimensional subspace $L$ of $W$, there exists a nonzero $h\in T$ with $h(U)=L$.
\end{enumerate}
\end{theorem}
\begin{proof}
Since $W=HM$ is fully invariant, every endomorphism is represented relative to the $k$-vector space decomposition $M=U\oplus W$ by a block matrix $\begin{pmatrix}A&0\\ C&D\end{pmatrix}$, where $A\in\End_k(U)$, $D\in\End_k(W)$ and $C\in\Hom_k(U,W)$. The upper right block is zero because $f(W)\subseteq W$.

For $h\in T$, the corresponding radical action sends $(u,w)$ to $(0,h(u))$. Applying $f$ before and after this action gives $(0,h(Au))$ and $(0,Dh(u))$, respectively. Thus $R$-linearity is equivalent to $Dh=hA$ for every $h\in T$; there is no restriction on $C$. The block matrix is invertible exactly when $A$ and $D$ are invertible, by the determinant formula for block triangular matrices. Its image lies in $W$ exactly when $A=0$. In that case $Dh=0$ for every $h\in T$, and since $W=\sum_{h\in T}h(U)$, we also have $D=0$.

Suppose $M$ is IMM. If a pair $(A,D)\ne(0,0)$ satisfies the compatibility relations, choose $C=0$. The resulting endomorphism cannot have image contained in $W$, by the preceding observation. Theorem~\ref{thm:squarezero} therefore implies that it is invertible, proving (i). For a line $L\subseteq W$, the same theorem gives $L=IM$ for a proper ideal $I\subseteq H$. Since $IM=\sum_{h\in\rho(I)}h(U)$ is nonzero, at least one of these images is nonzero. It is contained in $L$, so it equals $L$. This proves (ii).

Conversely, assume (i) and (ii). If an endomorphism is not invertible, (i) forces $(A,D)=(0,0)$, so its image lies in $W$. Let $N\subseteq W$ have basis $v_1,\ldots,v_r$. Choose $h_i\in T$ with $h_i(U)=kv_i$ and lifts $b_i\in H$ with $\rho(b_i)=h_i$. The subspace $I=\sum_i kb_i$ is an ideal of $R$, because $H^2=0$ and multiplication by $(a,h)$ on $H$ is multiplication by $a$. Hence $IM=\sum_i h_i(U)=N$. For $N=0$ take $I=0$. Both conditions of Theorem~\ref{thm:squarezero} are satisfied, so $M$ is IMM.
\end{proof}
\begin{example}
Let $U=W=k^2$ and let $T$ be the space of upper triangular $2\times2$ matrices. For each nonzero $w\in W$, the matrix with first column zero and second column $w$ belongs to $T$ and has image $kw$. Thus condition (ii) holds. The relation $Dh=hA$ with $h=I_2$ gives $D=A$. Write $A=\begin{pmatrix}a&b\\c&d\end{pmatrix}$. Commuting with $E_{11}$ gives $b=c=0$, and commuting with $E_{12}$ gives $a=d$. Thus $A$ is scalar. Hence (i) holds as well. Taking $H=T$, we obtain a faithful noncyclic IMM-module over a four-dimensional local algebra, with $\dim_k M=4$ and $\dim_k H=3$. In contrast to Theorem~\ref{thm:matrix}, the action space is a proper subspace of $\Hom_k(U,W)$.
\end{example}
\begin{example}
Let $U=W=k^2$ and let $H=T=kI_2$. Condition (i) fails: take $A=D=E_{11}$. Condition (ii) also fails, since every nonzero map in $T$ is surjective. The corresponding module is not IMM, although $HM=W$ and $\operatorname{Soc}(M)=W$.
\end{example}

\subsection{Classification in the square-zero case}
The following results do not require a coefficient field. A coefficient field is a subfield of a local ring mapping isomorphically onto its residue field.

\medskip
\noindent\textbf{Matlis duality in the Artinian case.}
Let $(S,\mathfrak n,k)$ be an Artinian local ring and put $E=E_S(k)$, the injective hull of its residue field. Recall that an injective module has the extension property: every homomorphism from a submodule into it extends to the ambient module. The inclusion $k\subseteq E$ is essential, meaning that every nonzero submodule of $E$ meets $k$ nontrivially. In particular, $\operatorname{Soc}(E)=k$.

For an $S$-module $L$ of finite length, put $D(L)=\Hom_S(L,E)$, with scalar action $(sg)(x)=sg(x)$. For a homomorphism $f:L\to N$, define $D(f):D(N)\to D(L)$ by $D(f)(g)=g\circ f$. Thus $D$ reverses the direction of morphisms. Since $E$ is injective, a short exact sequence $0\to L\to M\to N\to0$ gives a short exact sequence $0\to D(N)\to D(M)\to D(L)\to0$.

By Matlis duality in the Artinian case \cite{matlis}, $D(L)$ has finite length and the evaluation map $\eta_L:L\to D(D(L))$, defined by $\eta_L(x)(g)=g(x)$, is an isomorphism. The functor preserves length: indeed, $D(k)\cong\operatorname{Soc}(E)\cong k$, and exactness applied to a composition series gives the assertion. Evaluation at $1$ identifies $D(S)$ with $E$. Biduality then gives $D(E)\cong S$; the latter identification is precisely the scalar isomorphism $S\to\End_S(E)$.

\begin{figure}[htbp]
\centering
\begin{tikzpicture}
\node[draw,rounded corners,fill=blue!8,minimum width=4.5cm,minimum height=.85cm] (lt) at (0,1.3) {$L/\mathfrak nL$ (top)};
\node[draw,rounded corners,fill=teal!12,minimum width=4.5cm,minimum height=.85cm] (ls) at (0,-1.3) {$\operatorname{Soc}(L)$};
\node[draw,rounded corners,fill=blue!8,minimum width=4.5cm,minimum height=.85cm] (rt) at (7,1.3) {$D(L)/\mathfrak nD(L)$ (top)};
\node[draw,rounded corners,fill=teal!12,minimum width=4.5cm,minimum height=.85cm] (rs) at (7,-1.3) {$\operatorname{Soc}(D(L))$};
\draw[->,thick] (lt.east) -- (rs.west);
\draw[->,thick] (ls.east) -- (rt.west);
\node[fill=white,inner sep=2pt] at (3.5,0) {$D$};
\end{tikzpicture}
\caption{Matlis duality exchanges the top and the socle up to the isomorphisms in \eqref{eq:matlis_top_socle}.}
\label{fig:matlis_layers}
\end{figure}
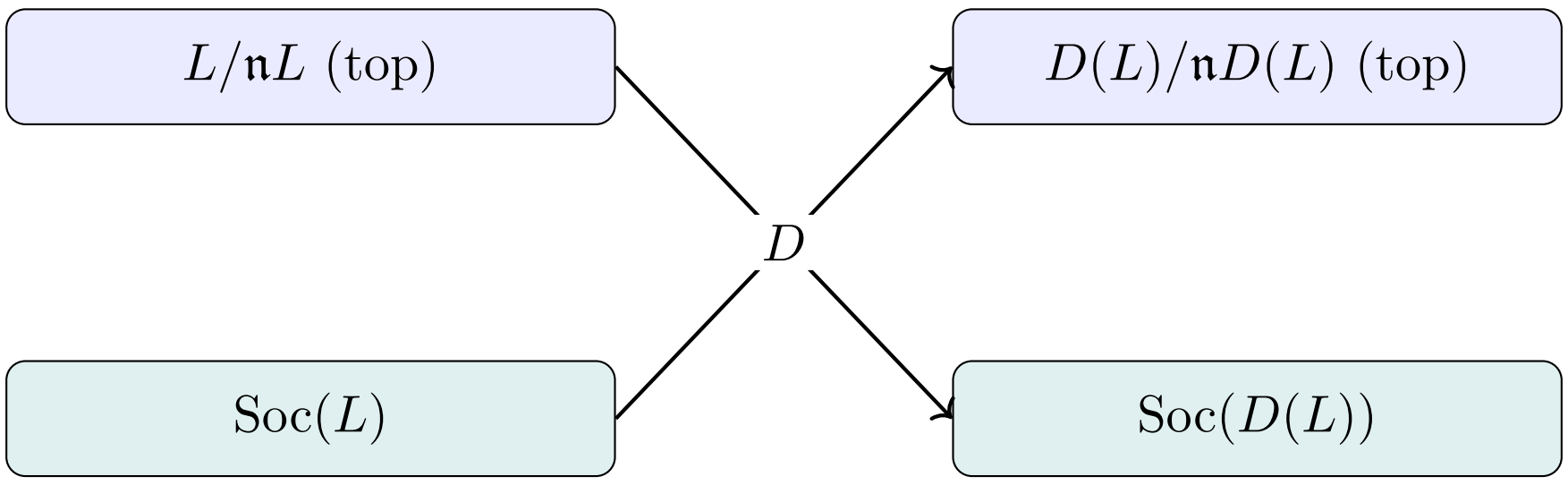

The relation between the top and the socle is particularly useful here. For every finite-length $S$-module $L$, we have
\begin{equation}\label{eq:matlis_top_socle}
D(L/\mathfrak nL)\cong\operatorname{Soc}(D(L)),\qquad
D(\operatorname{Soc}(L))\cong D(L)/\mathfrak nD(L).
\end{equation}
To see the first isomorphism, observe that precomposition with the quotient map identifies $D(L/\mathfrak nL)$ with the maps $g:L\to E$ vanishing on $\mathfrak nL$. By $S$-linearity, this is equivalent to $\mathfrak n g=0$, so these maps form the socle of $D(L)$. Applying the first isomorphism to $D(L)$ and then applying $D$, using biduality, gives the second isomorphism.
In particular, if $L$ has simple socle, then the top of $D(L)$ has dimension one over $k$. Nakayama's lemma implies that $D(L)$ is cyclic. Figure~\ref{fig:matlis_layers} summarizes these relationships.

For a concrete illustration, return to the ring $R=k[X,Y]/(X,Y)^2$ of Example~6.4. Its maximal ideal $\mathfrak m$ has dimension two and equals $\operatorname{Soc}(R)$. The regular module has length three and top of dimension one. Its dual $E_R(k)$ also has length three, but its top has dimension two and its socle has dimension one, by \eqref{eq:matlis_top_socle}. Thus $E_R(k)$ requires two generators, whereas $R$ requires only one. Both are IMM: $R$ is cyclic and every endomorphism of $E_R(k)$ is scalar. The classification below shows why these two modules play a distinguished role.

\begin{theorem}\label{thm:simple_radical}
Let $(R,\mathfrak m,k)$ be an Artinian local ring with $\mathfrak m^2=0$ and let $M$ be a finitely generated module with $\dim_k\mathfrak mM=1$. Put $S=R/\operatorname{Ann}_R(M)$. The following conditions are equivalent:
\begin{enumerate}
\item[(i)] $M$ is IMM;
\item[(ii)] $\operatorname{Soc}(M)=\mathfrak mM$;
\item[(iii)] $M$ has a unique simple submodule;
\item[(iv)] every endomorphism of $M$ is scalar;
\item[(v)] $M\cong E_S(k)$.
\end{enumerate}
\end{theorem}
\begin{proof}
(i) $\Rightarrow$ (ii) follows from Theorem~\ref{thm:soc}, since $\mathfrak mM\ne0$ implies that $M$ is not simple. Since $\mathfrak m^2=0$, the one-dimensional space $\mathfrak mM$ is a simple submodule. The socle is the sum of all simple submodules, so (ii) and (iii) are equivalent.

(iii) $\Rightarrow$ (v) Put $S=R/\operatorname{Ann}_R(M)$ and let $\mathfrak n$ be its maximal ideal. The action of $S$ on $M$ is faithful by construction. The residue field remains $k$, and the $R$-submodules and $S$-submodules of $M$ coincide. Write $E=E_S(k)$ and $X=D(M)=\Hom_S(M,E)$.

First we show that $X$ is cyclic. A map $g:X\to E$ factors through $X/\mathfrak nX$ if and only if $g(\mathfrak nX)=0$. By $S$-linearity this is equivalent to $\mathfrak n g=0$ in $D(X)$. Consequently, precomposition with the quotient map gives an isomorphism $D(X/\mathfrak nX)\cong(0:_{D(X)}\mathfrak n)$. By biduality, $D(X)\cong M$, and the right-hand side identifies with $\operatorname{Soc}(M)$. This socle is simple by (iii). Since Matlis duality preserves length, $X/\mathfrak nX$ has length one, hence dimension one over $k$. Nakayama's lemma now gives a single generator of $X$.

Next we show that $X$ is faithful. For $s\in S$, let $\mu_s:M\to M$ be multiplication by $s$. Its dual sends $g\in X$ to $g\circ\mu_s$, which equals $sg$ by $S$-linearity. Since the duality is faithful, $D(\mu_s)=0$ if and only if $\mu_s=0$. Thus $\operatorname{Ann}_S(X)=\operatorname{Ann}_S(M)=0$.

Choose a generator $z$ of $X$. The surjection $S\to X$, $s\mapsto sz$, has kernel $\operatorname{Ann}_S(X)=0$. Therefore $X\cong S$. Applying $D$ and using biduality gives $M\cong D(X)\cong D(S)\cong E_S(k)$.

(v) $\Rightarrow$ (iv) Since the action factors through $S$, we have $\End_R(M)=\End_S(M)$. The scalar isomorphism $S\cong\End_S(E_S(k))$ shows that every endomorphism is multiplication by an element of $S$, and hence by a lift in $R$.

(iv) $\Rightarrow$ (i) If $f$ is multiplication by $r\in R$, then $f(M)=rM=(r)M$.
\end{proof}

\begin{figure}[htbp]
\centering
\begin{tikzpicture}
\node[draw,rounded corners,fill=yellow!18,minimum width=5cm,minimum height=1cm] (u) at (0,1.8) {$U=M/\mathfrak mM$ (top)};
\node[draw,rounded corners,fill=teal!15,minimum width=5cm,minimum height=1cm] (w) at (0,-.2) {$W=\mathfrak mM$ (radical)};
\node[draw,rounded corners,fill=blue!10] (a) at (5,0.8) {$a\in\mathfrak m$};
\draw[->,thick] (u)--node[left] {$\rho(a)$} (w);
\draw[dashed,->] (a)--(1.0,.8);
\node at (0,-1.05) {$\mathfrak mW=0$};
\node at (-4,1.8) {$\dim_k U=u$};
\node at (-4,-.2) {$\dim_k W=w$};
\node at (5,.15) {$\dim_k\mathfrak m=d$};
\end{tikzpicture}
\caption{The action of the maximal ideal on the top and radical of a module when $\mathfrak m^2=0$.}
\label{fig:actionlayers}
\end{figure}
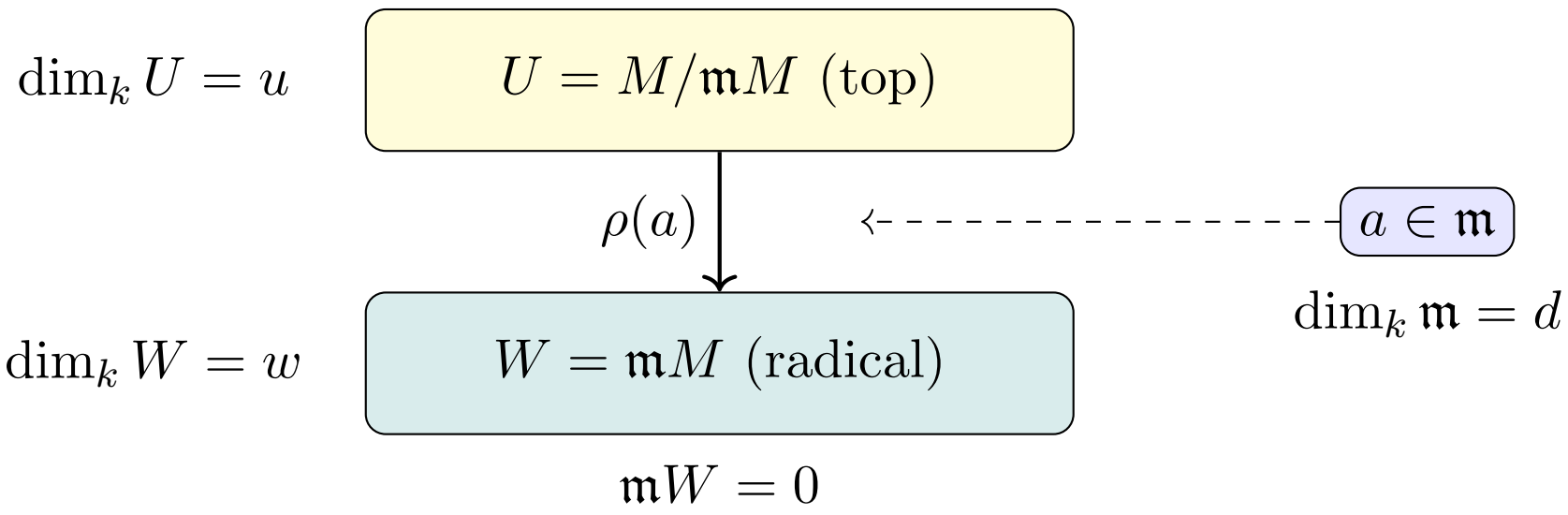

When $\mathfrak m^2=0$, the three modules $\mathfrak m$, $U=M/\mathfrak mM$ and $W=\mathfrak mM$ are annihilated by $\mathfrak m$ and hence are naturally vector spaces over $k=R/\mathfrak m$. Multiplication by $a\in\mathfrak m$ sends a representative of a class in $U$ into $W$, independently of the representative, because $aW=0$. Figure~\ref{fig:actionlayers} illustrates this action. The top $U$ is a quotient, not necessarily a submodule of $M$; no splitting of $M$ is assumed.

\begin{theorem}\label{thm:dimension_bounds}
Let $(R,\mathfrak m,k)$ be an Artinian local ring with $\mathfrak m^2=0$ and let $M$ be a nonsimple finitely generated faithful IMM-module. Put $d=\dim_k\mathfrak m$, $u=\dim_k(M/\mathfrak mM)$ and $w=\dim_k\mathfrak mM$. Then $w\leq d\leq uw$ and $u\leq dw$.
\end{theorem}
\begin{proof}
Put $U=M/\mathfrak mM$ and $W=\mathfrak mM$. Since $\mathfrak m^2=0$, the map $\rho:\mathfrak m\to\Hom_k(U,W)$, defined by $\rho(a)(x+\mathfrak mM)=ax$, is well defined and $k$-linear. If $\rho(a)=0$, then $ax=0$ for every $x\in M$. Thus $a\in\operatorname{Ann}_R(M)=0$, proving injectivity. Since $\dim_k\Hom_k(U,W)=uw$, we obtain $d\leq uw$.

Let $w_1,\ldots,w_w$ be a basis of $W$. By Theorem~\ref{thm:soc}, each $kw_i=I_iM$ for some ideal $I_i\subseteq\mathfrak m$. Choose $a_i\in I_i$ with $a_iM\ne0$. Then $a_iM=kw_i$. To see that the maps $\rho(a_i)$ are linearly independent, suppose $\sum_i c_i\rho(a_i)=0$. Evaluating at any $v\in U$ gives a sum of vectors in the independent lines $kw_i$. Each term $c_i\rho(a_i)(v)$ must therefore vanish for every $v$. As $\rho(a_i)\ne0$, we have $c_i=0$ for all $i$. Thus $w\leq\dim_k\rho(\mathfrak m)=d$.

The map $U\to\Hom_k(\mathfrak m,W)$ sending $\bar x$ to $(a\mapsto ax)$ is well defined since $\mathfrak m^2M=0$. Its kernel consists precisely of the classes of elements annihilated by $\mathfrak m$, namely $\operatorname{Soc}(M)/\mathfrak mM$. By Theorem~\ref{thm:soc}, this quotient is zero. The map is therefore injective, and the dimension of its codomain is $dw$. Hence $u\leq dw$.
\end{proof}

\begin{theorem}\label{thm:cyclic_dimension}
Under the hypotheses of Theorem~\ref{thm:dimension_bounds}, $M$ is cyclic if and only if $w=d$.
\end{theorem}
\begin{proof}
If $M$ is cyclic, faithfulness gives $M\cong R$, so $w=d$.

Conversely, suppose $w=d$. With the notation of the preceding proof, the maps $h_i=\rho(a_i)$ form a basis of $T=\rho(\mathfrak m)$. Write $h_i(x)=\lambda_i(x)w_i$, where $0\ne\lambda_i\in U^*$. For distinct $i,j$, Theorem~\ref{thm:soc} gives an element $h\in T$ with image $k(w_i+w_j)$. Expressing $h$ in the basis $(h_1,\ldots,h_d)$ gives $h=c_ih_i+c_jh_j$, because all coefficients along the other basis vectors of $W$ must vanish. Both remaining coefficients are nonzero since the image is the line $k(w_i+w_j)$, rather than either coordinate line. For every $x\in U$, the two coordinates of $h(x)$ along $w_i,w_j$ must agree, giving $c_i\lambda_i(x)=c_j\lambda_j(x)$. Fix $\lambda=\lambda_1$. Taking $i=1$ and each $j>1$ shows that every $\lambda_j$ is a nonzero scalar multiple of $\lambda$; for $d=1$ no comparison is needed. Since the $h_i$ form a basis of $T$, the common kernel of all maps in $T$ equals the intersection of the kernels of the $h_i$, which is $\ker\lambda$.

A class $x+\mathfrak mM$ belongs to this common kernel exactly when $\mathfrak m x=0$, that is, when $x\in\operatorname{Soc}(M)=\mathfrak mM$. Hence $\ker\lambda=0$. The nonzero functional $\lambda:U\to k$ is therefore injective, so $u=1$. Nakayama's lemma gives that $M$ is cyclic.
\end{proof}

\begin{theorem}\label{thm:dimension_two}
Let $(R,\mathfrak m,k)$ be an Artinian local ring with $\mathfrak m^2=0$ and $\dim_k\mathfrak m=2$. A finitely generated faithful $R$-module $M$ is IMM if and only if $M\cong R$ or $M\cong E_R(k)$.
\end{theorem}
\begin{proof}
Suppose $M$ is IMM. Since $M$ is faithful and $\mathfrak m\ne0$, we have $\mathfrak mM\ne0$. Theorem~\ref{thm:dimension_bounds} gives $1\leq w\leq2$. If $w=2$, Theorem~\ref{thm:cyclic_dimension} gives that $M$ is cyclic, hence $M\cong R$. If $w=1$, Theorem~\ref{thm:simple_radical} gives $M\cong E_R(k)$. Conversely, both modules are faithful and have only scalar endomorphisms, so both are IMM.
\end{proof}

\begin{corollary}\label{cor:dimension_two_all}
Let $(R,\mathfrak m,k)$ be Artinian local with $\mathfrak m^2=0$ and $\dim_k\mathfrak m\leq2$. Every nonzero finitely generated IMM-module $M$ is either cyclic or isomorphic to $E_R(k)$. The noncyclic case occurs precisely when $\dim_k\mathfrak m=2$ and $M\cong E_R(k)$.
\end{corollary}
\begin{proof}
Pass to $S=R/\operatorname{Ann}_R(M)$, over which $M$ is faithful and remains IMM. If the maximal ideal of $S$ has dimension at most one, Corollary~\ref{cor:principal-local} gives cyclicity. Otherwise $\dim_k\mathfrak m=2$ and $S=R$, so Theorem~\ref{thm:dimension_two} applies. In this case Matlis duality identifies the dual of $E_R(k)/\mathfrak m E_R(k)$ with $\operatorname{Soc}(R)=\mathfrak m$, which has dimension two. Thus $E_R(k)$ is not cyclic.
\end{proof}

In particular, Example~\ref{ex:noncyclic} is, up to isomorphism, the only noncyclic finitely generated IMM-module over $k[X,Y]/(X,Y)^2$.

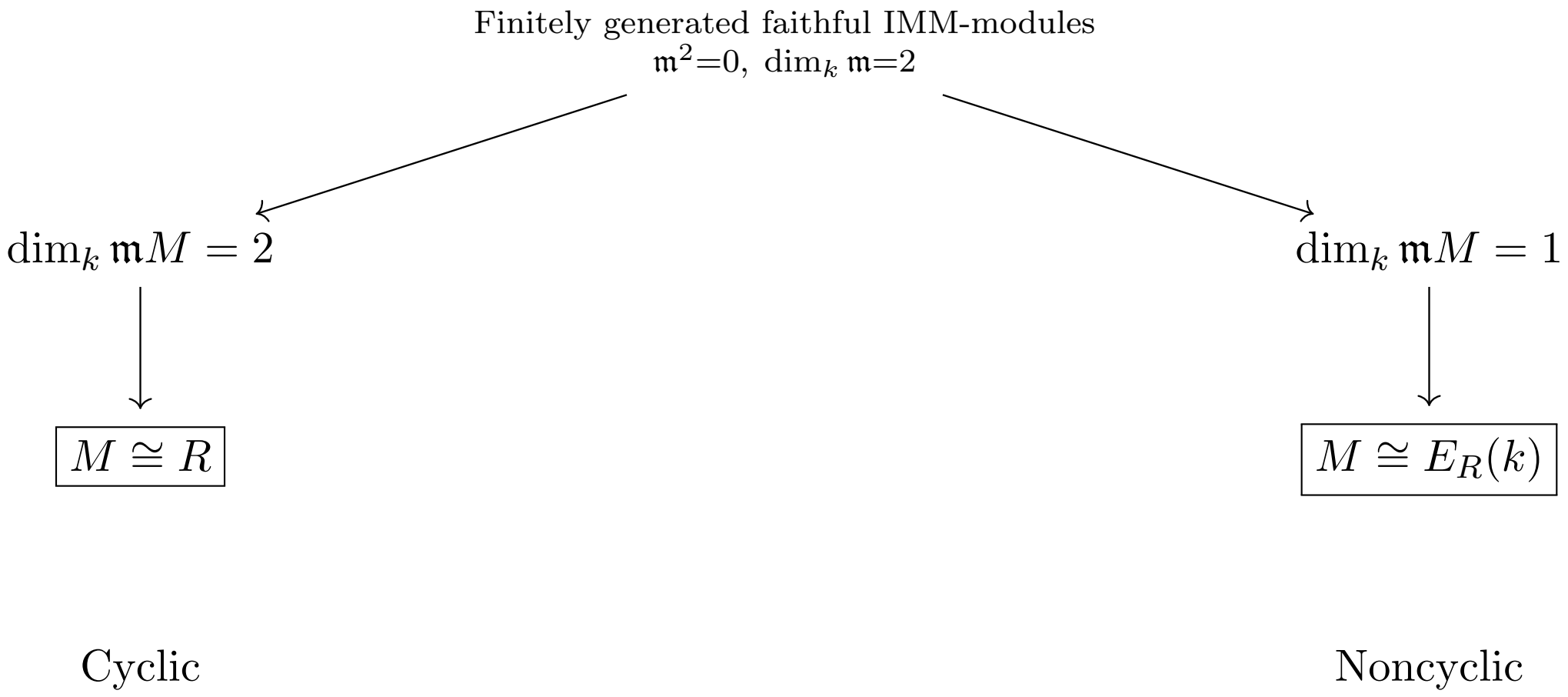
\begin{figure}[htbp]
\centering
\begin{tikzcd}[row sep=large,column sep=large]
& \substack{\text{Finitely generated faithful IMM-modules}\\ \mathfrak m^2=0,\ \dim_k\mathfrak m=2} \arrow[dl] \arrow[dr] & \\
\dim_k\mathfrak mM=2 \arrow[d] && \dim_k\mathfrak mM=1 \arrow[d] \\
\boxed{M\cong R} && \boxed{M\cong E_R(k)} \\
\text{Cyclic} && \text{Noncyclic}
\end{tikzcd}
\caption{Classification of finitely generated faithful IMM-modules when $\mathfrak m^2=0$ and $\dim_k\mathfrak m=2$.}
\label{fig:square_zero_classification}
\end{figure}

Figure~\ref{fig:square_zero_classification} illustrates Theorem~\ref{thm:dimension_two}.

\subsection{The case of a three-dimensional maximal ideal}
\begingroup\color{black}
\begin{proposition}\label{prop:dimension_three}
Let $(R,\mathfrak m,k)$ be Artinian local with $\mathfrak m^2=0$ and $\dim_k\mathfrak m=3$. If $M$ is a finitely generated faithful IMM-module with $w=\dim_k\mathfrak mM=2$, then $2\leq u=\dim_k(M/\mathfrak mM)\leq3$.
\end{proposition}
\begin{proof}
Put $U=M/\mathfrak mM$, $W=\mathfrak mM$ and $T=\rho(\mathfrak m)$, as in Theorem~\ref{thm:dimension_bounds}. Faithfulness gives $\dim_k T=3$, and the common kernel of the maps in $T$ is zero by Theorem~\ref{thm:dimension_bounds} and its proof. Choose a basis $w_1,w_2$ of $W$. By Theorem~6.7, there exist rank-one maps $h_1,h_2,h_3\in T$ with images $kw_1$, $kw_2$ and $k(w_1+w_2)$, respectively.

\textit{Case 1:} The maps $h_1,h_2,h_3$ are linearly independent. Since $\dim_k T=3$, they form a basis of $T$. Their common kernel is zero, so the map $U\to kw_1\oplus kw_2\oplus k(w_1+w_2)$ given by $v\mapsto(h_1(v),h_2(v),h_3(v))$ is injective. Hence $u\leq3$.

\textit{Case 2:} The three maps are linearly dependent. The maps $h_1,h_2$ are independent because their images are distinct lines, and $h_3=ah_1+bh_2$ for some $a,b\in k$. Write $h_i=w_i\lambda_i$ for $i=1,2$ and $h_3=(w_1+w_2)\lambda_3$, where the $\lambda_i$ are nonzero linear functionals. For each $v\in U$, the equality $h_3(v)=ah_1(v)+bh_2(v)$ reads $\lambda_3(v)(w_1+w_2)=a\lambda_1(v)w_1+b\lambda_2(v)w_2$. Comparing the two coordinates in the basis $(w_1,w_2)$ gives $a\lambda_1=\lambda_3=b\lambda_2$. In particular, $a,b\ne0$ and $\ker h_1=\ker h_2$. Complete $h_1,h_2$ to a basis $h_1,h_2,g$ of $T$. Then $\ker h_1\cap\ker g=\ker h_1\cap\ker h_2\cap\ker g=0$, since the three maps form a basis of $T$. The map $v\mapsto(h_1(v),g(v))$ embeds $U$ into $kw_1\oplus\operatorname{Im}g$, so $u\leq1+\operatorname{rank}g\leq3$. Finally, $3\leq2u$ by Theorem~\ref{thm:dimension_bounds}.
\end{proof}
\begin{corollary}\label{cor:dimension_pairs_three}
Under the ring hypotheses of Proposition~\ref{prop:dimension_three}, the possible pairs $(u,w)$ for finitely generated faithful IMM-modules are contained in $\{(1,3),(2,2),(3,2),(3,1)\}$. All four pairs occur over $k[X,Y,Z]/(X,Y,Z)^2$ for every field $k$.
\end{corollary}
\begin{proof}
By Theorem~\ref{thm:dimension_bounds}, $1\leq w\leq3$. For $w=3$, Theorem~\ref{thm:cyclic_dimension} gives $M\cong R$. For $w=1$, Theorem~\ref{thm:simple_radical} gives $M\cong E_R(k)$, whose top has dimension three by Matlis duality. For $w=2$, apply Proposition~\ref{prop:dimension_three}. The regular module and the injective hull realize the extreme pairs. Example~6.13 realizes $(2,2)$, and the next example realizes $(3,2)$.
\end{proof}
\begin{example}\label{ex:dimension_five}
Let $R=k[X,Y,Z]/(X,Y,Z)^2$, with residue classes $x,y,z$. Let $M$ have basis $u_1,u_2,u_3,w_1,w_2$, with nonzero actions $xu_1=w_1$, $yu_1=w_2$, $zu_2=w_1$ and $zu_3=w_2$. All other actions of $x,y,z$ on the basis elements are zero. The action space is
\[
T=\left\{\begin{pmatrix}a&c&0\\ b&0&c\end{pmatrix}:a,b,c\in k\right\}.
\]
The action is faithful: if $r=t+ax+by+cz$ annihilates $M$, applying $r$ to $w_1$ gives $t=0$, applying it to $u_1$ gives $a=b=0$, and applying it to $u_2$ gives $c=0$. Every line $k(aw_1+bw_2)$, with $(a,b)\ne(0,0)$, is the image of the matrix in $T$ with first column $(a,b)^{\mathsf T}$ and remaining columns zero. Let $(A,D)$ satisfy $Dh=hA$ for all $h\in T$. Write $A=(a_{ij})$ and $D=(d_{ij})$. For the basis maps $h_1=E_{11}$ and $h_2=E_{21}$ (rectangular $2\times3$ matrix units), the equations $Dh_i=h_iA$ are
\[
\begin{pmatrix}d_{11}&0&0\\d_{21}&0&0\end{pmatrix}=
\begin{pmatrix}a_{11}&a_{12}&a_{13}\\0&0&0\end{pmatrix},\qquad
\begin{pmatrix}d_{12}&0&0\\d_{22}&0&0\end{pmatrix}=
\begin{pmatrix}0&0&0\\a_{11}&a_{12}&a_{13}\end{pmatrix}.
\]
These equalities give $d_{21}=d_{12}=0$, $d_{11}=d_{22}=a_{11}=t$ and $a_{12}=a_{13}=0$. For $h_3=E_{12}+E_{23}$, the rows of $h_3A$ are the second and third rows of $A$. Since $Dh_3=th_3$, these rows must be $(0,t,0)$ and $(0,0,t)$, respectively. Hence $A=tI_3$ and $D=tI_2$. Theorem~\ref{thm:linearcriterion} shows that $M$ is IMM. Moreover, every endomorphism is determined by $t\in k$ and an arbitrary map $C:U\to W$. Thus $\dim_k\End_R(M)=7$, whereas $\dim_k R=4$. In particular, not every endomorphism is scalar. For instance, take $t=0$ and $C(u_2)=w_2$, $C(u_1)=C(u_3)=0$. This defines an endomorphism by the block criterion, but $C\notin T$: the entry in position $(2,2)$ of every matrix in $T$ is zero. Thus this endomorphism is not scalar. Its image is $kw_2=yM$, as required by the IMM-property.
\end{example}
\begin{table}[htbp]
\centering
\begin{tabular}{cccl}
\hline
$d$ & $u$ & $w$ & Representative in the split case \\
\hline
2 & 1 & 2 & $R$ \\
2 & 2 & 1 & $E_R(k)$ \\
3 & 1 & 3 & $R$ \\
3 & 2 & 2 & Example~6.13 \\
3 & 3 & 2 & Example~\ref{ex:dimension_five} \\
3 & 3 & 1 & $E_R(k)$ \\
\hline
\end{tabular}
\caption{Possible dimension pairs for faithful finitely generated IMM-modules in the split square-zero case, for $d=2,3$. Representatives for $d=3$ need not exhaust the isomorphism classes.}
\end{table}
\begin{remark}
The preceding results determine the possible dimension pairs in the split case, but do not classify the modules up to isomorphism. The bound in Proposition~\ref{prop:dimension_three} does not require a coefficient field.
\end{remark}
\endgroup

\section{Characterizations of Artinian rings}
The examples above suggest that the number of generators of the maximal ideal determines whether noncyclic IMM-modules exist. To obtain a characterization without assuming that the residue field embeds into the ring, we use the injective hull of the residue field.
We use the Matlis duality recalled in Section~6.4.
\begin{theorem}\label{thm:artinian}
Let $(R,\mathfrak m)$ be an Artinian local ring. The following conditions are equivalent:
\begin{enumerate}
\item[(i)] Every finitely generated IMM-module is a multiplication module.
\item[(ii)] Every finitely generated IMM-module is cyclic.
\item[(iii)] $R$ is a principal ideal ring.
\end{enumerate}
\end{theorem}
\begin{proof}
$(i)\Leftrightarrow(ii)$ A finitely generated multiplication module over a local ring is cyclic, as shown in the proof of Corollary~5.5. Conversely, every cyclic module is a multiplication module.

$(iii)\Rightarrow(ii)$ This follows from Corollary~\ref{cor:principal-local}.

$(ii)\Rightarrow(iii)$ Suppose that $R$ is not a principal ideal ring and put $k=R/\mathfrak m$. Then $\dim_k(\mathfrak m/\mathfrak m^2)\geq2$. Indeed, if this dimension were at most one, Nakayama's lemma would imply that $\mathfrak m$ is principal. Since $\mathfrak m$ is nilpotent, every nonzero ideal would then be a power of $\mathfrak m$: if $\mathfrak m=(\pi)$ and $I\subseteq(\pi^j)$ but $I\nsubseteq(\pi^{j+1})$, some element of $I$ has the form $u\pi^j$ with $u$ a unit. Thus $I=(\pi^j)$, a contradiction.

Set $S=R/\mathfrak m^2$, $\mathfrak n=\mathfrak m/\mathfrak m^2$ and $E=E_S(k)$. By Matlis duality, $E$ has finite length and the scalar map $S\to\End_S(E)$ is an isomorphism. Thus every endomorphic image of $E$ is a principal ideal multiple of $E$. Hence $E$ is IMM over $S$. It is also IMM over $R$, since the action factors through $S$ and every ideal of $S$ is the image of an ideal of $R$.

We show that $E$ is not cyclic. Let $D=\Hom_S(-,E)$. The quotient map $E\to E/\mathfrak nE$ identifies $D(E/\mathfrak nE)$ with the submodule of $D(E)$ consisting of maps vanishing on $\mathfrak nE$. By $S$-linearity, this is precisely $(0:_{D(E)}\mathfrak n)$. Under $D(E)\cong S$, it identifies with $(0:_S\mathfrak n)=\operatorname{Soc}(S)$.

Since $\mathfrak n^2=0$ and $\mathfrak n\ne0$, we have $\operatorname{Soc}(S)=\mathfrak n$: the inclusion $\mathfrak n\subseteq(0:_S\mathfrak n)$ is clear, and no unit annihilates $\mathfrak n$. Matlis duality preserves the length of finite-length modules, and both $E/\mathfrak nE$ and $\mathfrak n$ are $k$-vector spaces. Therefore $\dim_k(E/\mathfrak nE)=\dim_k\mathfrak n\geq2$. By Nakayama's lemma, $E$ cannot be cyclic. This contradicts (ii).
\end{proof}
\begin{corollary}
Let $R$ be a commutative Artinian ring. Then every finitely generated IMM-module is a multiplication module if and only if every finitely generated IMM-module is cyclic, if and only if $R$ is a principal ideal ring.
\end{corollary}
\begin{proof}
Write $R=\prod_{i=1}^t R_i$ with each $R_i$ Artinian local. The IMM-property, the multiplication property and cyclicity are componentwise under the canonical decomposition $M=\bigoplus_i e_iM$. Apply Theorem~\ref{thm:artinian} to each factor. For necessity, any finitely generated IMM-module over a factor can be regarded as an IMM-module over $R$ with all other components zero.
\end{proof}

\section{Quotients and Rickart modules}
\subsection{Lifting endomorphisms}
A quotient of a multiplication module is again a multiplication module. For IMM-modules, however, a quotient may acquire new endomorphisms. The following sufficient condition avoids this obstruction.
\begin{proposition}
Let $M$ be IMM and $N$ a submodule. If every endomorphism of $M/N$ lifts to an endomorphism of $M$, then $M/N$ is IMM.
\end{proposition}
\begin{proof}
Write $\pi:M\to M/N$ for the quotient map and let $g\in\End_R(M/N)$. By hypothesis, there exists $f\in\End_R(M)$ with $g\pi=\pi f$. Since $M$ is IMM, choose an ideal $I$ such that $f(M)=IM$. Surjectivity of $\pi$ gives $g(M/N)=g\pi(M)=\pi f(M)=\pi(IM)=I(M/N)$. This proves the assertion.
\end{proof}
\subsection{Rickart and dual Rickart modules}
Recall that a module is Rickart if the kernel of each endomorphism is a direct summand, and dual Rickart if the image of each endomorphism is a direct summand. Over local rings, indecomposability makes these conditions particularly restrictive for finitely generated IMM-modules.

\begin{proposition}
Suppose that every endomorphism of $M$ is scalar. Then $M$ is IMM. Moreover, if $M$ is a nonzero finitely generated IMM-module over a local ring, then it is dual Rickart if and only if every nonzero endomorphism is surjective.
\end{proposition}
\begin{proof}
The first assertion is immediate. Recall that a module is dual Rickart if every endomorphic image is a direct summand. By local indecomposability, the only direct summands are $0$ and $M$, giving the equivalence.
\end{proof}
\begin{corollary}
A nonzero finitely generated IMM-module over a local ring is dual Rickart if and only if it is simple.
\end{corollary}
\begin{proof}
If it is dual Rickart, multiplication by any $a\in\mathfrak m$ is either zero or surjective. Nakayama's lemma excludes surjectivity, so $\mathfrak mM=0$. The module is then a vector space over $R/\mathfrak m$, and indecomposability forces dimension one. The converse is clear.
\end{proof}

\begin{theorem}\label{thm:rickart}
Let $(R,\mathfrak m)$ be an Artinian local ring and $M$ a nonzero finitely generated IMM-module. The following conditions are equivalent:
\begin{enumerate}
\item[(i)] $M$ is simple;
\item[(ii)] $M$ is Rickart;
\item[(iii)] $M$ is dual Rickart;
\item[(iv)] $M$ is semisimple.
\end{enumerate}
\end{theorem}
\begin{proof}
By local indecomposability, the only direct summands of $M$ are $0$ and $M$. If $M$ is Rickart, the kernel of every nonzero endomorphism is zero. Since $M$ has finite length, every nonzero endomorphism is invertible. Hence $M$ is dual Rickart, and the preceding corollary gives simplicity. Every simple module is Rickart, dual Rickart and semisimple. Finally, a nonzero indecomposable semisimple module is simple.
\end{proof}
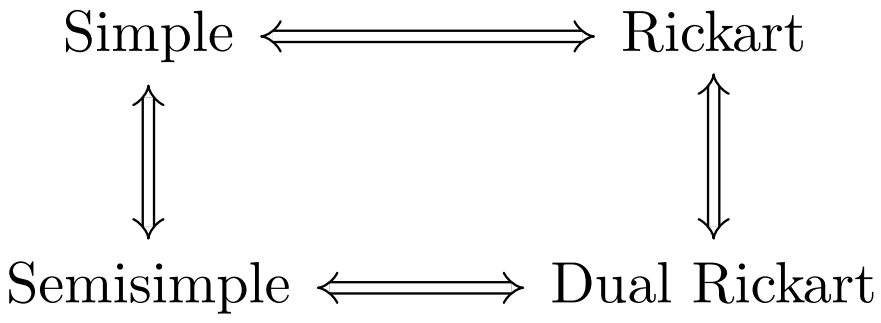
\begin{figure}[htbp]
\centering
\begin{tikzcd}[row sep=large,column sep=large]
\text{Simple} \arrow[r,Leftrightarrow] \arrow[d,Leftrightarrow] & \text{Rickart} \arrow[d,Leftrightarrow] \\
\text{Semisimple} \arrow[r,Leftrightarrow] & \text{Dual Rickart}
\end{tikzcd}
\caption{Equivalent properties of nonzero finitely generated IMM-modules over Artinian local rings.}
\label{fig:rickart}
\end{figure}

\subsection{Modules whose quotients are IMM}
Although individual quotients need not inherit the IMM-property, requiring it for all quotients leads back to multiplication modules. In fact, it is enough to test the vector spaces obtained by reduction modulo maximal ideals.
\begin{theorem}\label{thm:quotientsall}
For a finitely generated $R$-module $M$, the following conditions are equivalent:
\begin{enumerate}
\item[(i)] every quotient of $M$ is IMM;
\item[(ii)] $M/\mathfrak mM$ is IMM for every maximal ideal $\mathfrak m$ of $R$;
\item[(iii)] $M$ is a multiplication module;
\item[(iv)] $\dim_{R/\mathfrak m}(M/\mathfrak mM)\leq 1$ for every maximal ideal $\mathfrak m$ of $R$.
\end{enumerate}
\end{theorem}
\begin{proof}
Clearly (i) implies (ii). The equivalence (ii) $\Leftrightarrow$ (iv) follows from Corollary~3.2. Assume (iv). Localizing and applying Nakayama's lemma, we see that $M_{\mathfrak m}$ is cyclic or zero for every maximal ideal $\mathfrak m$. For any submodule $N\subseteq M$, put $I=(N:_RM)$. Finite generation gives $I_{\mathfrak m}=(N_{\mathfrak m}:_{R_{\mathfrak m}}M_{\mathfrak m})$. Since each $M_{\mathfrak m}$ is cyclic or zero, $N_{\mathfrak m}=I_{\mathfrak m}M_{\mathfrak m}$. Hence $(N/IM)_{\mathfrak m}=0$ for every maximal ideal, giving $N=IM$. Thus (iii) holds.

Finally, suppose that $M$ is a multiplication module and let $N\subseteq M$. Every submodule of $M/N$ is of the form $L/N$ for some $L\supseteq N$. Write $L=IM$. Then $L/N=I(M/N)$, so $M/N$ is a multiplication module and hence IMM.
\end{proof}
\begin{example}
In Example~\ref{ex:noncyclic}, $M/\mathfrak mM\cong k^2$ is not IMM. Thus even a faithful finite-length IMM-module may have a quotient that is not IMM. In particular, the lifting hypothesis in Proposition~8.1 cannot simply be omitted.
\end{example}

\begin{example}
The $\mathbb Z$-module $\mathbb Q$ is IMM, since every nonzero endomorphism is surjective. However, $\mathbb Q/\mathbb Z$ is not IMM. Indeed, it is divisible, so its only ideal multiples are $0$ and $\mathbb Q/\mathbb Z$. On the other hand, $\mathbb Q/\mathbb Z\cong\bigoplus_{p\ \mathrm{prime}}\mathbb Z(p^\infty)$, and the projection onto any primary component has a nonzero proper image.
\end{example}

\begin{remark}
Finite generation cannot be omitted in Theorem~\ref{thm:quotientsall}. The Pr\"ufer group $M=\mathbb Z(p^\infty)$ can be realized as $\mathbb Z[1/p]/\mathbb Z$, the union of its cyclic subgroups of orders $p^n$. Every proper subgroup is one of these finite cyclic subgroups: a subgroup containing elements of unbounded order contains all of them. The image of a nonzero endomorphism cannot be finite, since a homomorphic image of a divisible group is divisible and a finite divisible group is zero. Thus every nonzero endomorphism is surjective. The group $M$ is divisible and has proper nonzero submodules, so it is not a multiplication module. Every proper nonzero submodule is the kernel of multiplication by some power of $p$. Hence every nonzero quotient of $M$ is isomorphic to $M$ and is IMM. Moreover, $M/\mathfrak mM=0$ for every maximal ideal $\mathfrak m$ of $\mathbb Z$.
\end{remark}

\subsection{Relation to Other Multiplication-Type Modules}
Recall that an $R$-module $M$ is called a fully invariant multiplication module if every fully invariant submodule of $M$ is of the form $IM$ for some ideal $I$ of $R$. A submodule $N$ is projection invariant if $e(N)\subseteq N$ for every idempotent $e\in\End_R(M)$. Similarly, $M$ is called a projection invariant multiplication module if every projection invariant submodule of $M$ is of this form.

Every multiplication module belongs to both classes. However, the IMM condition concerns the images of endomorphisms rather than invariant submodules.
\begin{example}
Let $k$ be a field and $M=k^2$. The only fully invariant submodules of $M$ are $0$ and $M$. The same holds for projection invariant submodules: if $L$ is a line, choose $0\ne v\in L$ and $z\notin L$. The vectors $z,v-z$ form a basis, and the projection onto $kz$ along $k(v-z)$ sends $v$ to $z\notin L$. Thus $L$ is not projection invariant. Hence $M$ belongs to both classes mentioned above. However, the endomorphism $f:M\to M$, defined by $f(x,y)=(x,0)$, has image $k\times 0$. Since the only ideals of $k$ are $0$ and $k$, there is no ideal $I$ of $k$ such that $f(M)=IM$. Thus $M$ is not an IMM-module.
\end{example}
Conversely, the ideal $(X,Y)$ of $k[X,Y]$ is IMM by Theorem~5.4, but is not a multiplication module. Every endomorphism of this ideal is scalar, by the proof of Theorem~5.4, so every submodule is fully invariant and projection invariant. Thus neither of the two invariant multiplication conditions follows from IMM.

\subsection{Relation to Kernel Multiplication Modules}
\begin{proposition}
Let $R$ be a Pr\"ufer domain and $M$ a finitely presented $R$-module. Then $M$ is KM if and only if it is IMM, equivalently, if and only if it is a multiplication module.
\end{proposition}
\begin{proof}
Apply Theorem~5.3 and \cite[Theorem~7.5]{KM}.
\end{proof}
The KM and IMM properties are independent, even for finitely generated modules over commutative Noetherian rings. The module in Example~\ref{ex:cusp_KM_not_IMM} is KM but not IMM. Example~\ref{ex:noncyclic} is IMM but not KM by \cite[Theorem~9.6]{KM}, since it has finite length and is not cyclic.

\section*{Concluding remarks}
The image multiplication condition agrees with the multiplication condition in several classical settings, including finitely presented modules over Pr\"ufer domains. Over integrally closed domains, however, rank-one torsion-free modules provide a wider class of examples. The distinction from kernel multiplication modules is particularly visible over Artinian local rings: finite-length IMM-modules need not be cyclic. The square-zero case connects the problem to spaces of linear maps, and the classification for a two-dimensional maximal ideal identifies the regular module and the injective hull as the two faithful possibilities. In dimension three the possible dimension pairs are known in the split case, while classification up to isomorphism remains open within the present study.

\section{Further questions}
The results above separate the finite presentation issue from the local-to-global implication, and the behavior of individual quotients from the condition on all quotients. The following questions concern the remaining cases.
\begin{problem}
Classify finitely generated faithful IMM-modules over Artinian local rings $(R,\mathfrak m,k)$ with $\mathfrak m^2=0$ and $\dim_k\mathfrak m\geq3$. In dimension three the possible dimension pairs in the split case are known from Corollary~\ref{cor:dimension_pairs_three}, but the isomorphism classes remain to be determined.
\end{problem}
\begin{problem}
Determine whether the IMM-property is preserved by localization for finitely generated modules without assuming finite presentation.
\end{problem}
\begin{problem}
Determine which individual quotients of IMM-modules are IMM beyond the lifting criterion and the characterization in Theorem~\ref{thm:quotientsall}.
\end{problem}

\section*{Conflict of interest}

The authors declare that they have no conflicts of interest regarding
publication of this paper.

\section*{Funding}

The authors received no financial support for the research, authorship, or publication of this article.

\end{document}